\documentclass[hidelinks]{siamart251216}
\allowdisplaybreaks[2]

\usepackage{lipsum}
\usepackage{amsfonts}
\usepackage{graphicx}
\usepackage{epstopdf}
\usepackage{algorithmic}
\usepackage{hyperref}
\usepackage{enumitem}
\usepackage{multirow}
\usepackage{booktabs}
\usepackage{amssymb}
\usepackage{lmodern}
\usepackage{cases}
\usepackage[caption=false]{subfig}
\usepackage[T1]{fontenc}  
\setlist[itemize]{left=0pt}
\ifpdf
  \DeclareGraphicsExtensions{.eps,.pdf,.png,.jpg}
\else
  \DeclareGraphicsExtensions{.eps}
\fi

\newsiamthm{rek}{Remark}
\newsiamthm{alg}{Algorithm}
\newsiamremark{hypothesis}{Hypothesis}
\crefname{hypothesis}{Hypothesis}{Hypotheses}
\newsiamthm{claim}{Claim}
\newsiamremark{fact}{Fact}
\crefname{fact}{Fact}{Facts}

\headers{Mesh-Equidistributing and Energy-Stable Runge--Kutta Methods}{LEI CUI  AND GENGEN Zhang}

\title{Arbitrarily high-order Runge--Kutta methods with exact mesh equidistribution and energy stability for geometric flows of curves \thanks{Submitted to the editors DATE.
\funding{This work is supported by the National Natural Science Foundation of China (No. 12261103), the Yunnan Fundamental Research Project (No. 202301AT070117),  and Postgraduate Scientific Research Innovation Fund Project of Yunnan University (No. KC-262615351).}}}

\author{Lei Cui\thanks{School of Mathematics and Statistics, Yunnan University, Kunming 650504,  China   (\email{isleicui@163.com}).}
\and Gengen Zhang\thanks{Corresponding author. School of Mathematics and Statistics, Yunnan University, Kunming 650504,  China (\email{zhanggen036@ynu.edu.cn}).}}

\usepackage{amsopn}

\ifpdf
\hypersetup{
  pdftitle={Arbitrarily high-order Runge--Kutta methods with exact mesh equidistribution and energy stability for geometric flows of curves},
  pdfauthor={Lei Cui And Gengen Zhang}
}  

\fi   

\begin{document}
\maketitle

\begin{abstract}
	We propose a class of high-order, mesh-equidistributing and energy-stable Runge--Kutta (RK) methods for surface diffusion and curve-shortening flow  of closed planar curves. The schemes couple the parametric finite element approximation of the classical BGN formulation with algebraically stable RK time discretisation, recast in an equivalent fully discrete form. Within this formulation, the methods achieve exact mesh equidistribution and dissipate the discrete energy. Both properties follow intrinsically from the reformulated algebraically stable RK structure, requiring neither flow maps nor auxiliary variables. Arbitrarily high temporal order is attained through the Radau IIA and Lobatto IIIC methods, with orders $2q-1$ and $2q-2$, respectively (second to fifth order in our implementation).  Their order can be raised simply by adding stages. The fully implicit, strongly nonlinear systems are solved efficiently by a damped Newton iteration. Numerical experiments on several evolving curves confirm the expected high-order temporal accuracy, exact mesh equidistribution and energy stability, with the Newton iteration count falling to about three per step.
\end{abstract}



\section{Introduction}\label{Section1}

Geometric flows describe the evolution of curves and surfaces whose normal velocities are governed by intrinsic or extrinsic geometric quantities. Applications range from epitaxial growth \cite{1992PRL} and thermal grooving \cite{1957JAPMullins} to solid-state dewetting \cite{2017JCPBao,20SIAMJMAJW,15PRBWangY,20SISCZQ}. Of the flows studied to date, curve-shortening flow (CSF, the planar mean curvature flow) and surface diffusion flow (SDF) remain central. Here we focus on these two flows for closed curves.

In the plane, CSF and SDF evolve a smooth closed curve $\Gamma(t)\subset\mathbb{R}^2$, $t\in[0,T]$, according to
\begin{equation}\label{eq1.1}
	\mathcal{V} =\begin{cases}
		-\kappa\,\mathbf{n}, & \text{for CSF},\\[1mm]
		\partial_{ss}\kappa\,\mathbf{n}, & \text{for SDF},
	\end{cases}
\end{equation}
where $\mathcal{V}$ is the velocity, $s$ the arclength, $\kappa$ the curvature and $\mathbf{n}$ the outward unit normal. Both CSF and SDF are gradient flows of the perimeter functional, with CSF being the $L^2$-gradient flow and SDF the $H^{-1}$-gradient flow \cite{2020HNABGN}. Writing $L(t)$ for the perimeter of $\Gamma(t)$, one has \cite{2005Acta}
\begin{equation}\label{eq1.2}
	\frac{\mathrm{d}L(t)}{\mathrm{d}t}=
	\begin{cases}
		\displaystyle
		\int_{\Gamma(t)}\kappa(\mathcal{V}\cdot\mathbf{n})\,\mathrm{d}s
		=-\int_{\Gamma(t)}\kappa^2\,\mathrm{d}s\leq 0, & \text{for CSF},\\[4mm]
		\displaystyle
		\int_{\Gamma(t)}\kappa(\mathcal{V}\cdot\mathbf{n})\,\mathrm{d}s
		=-\int_{\Gamma(t)}(\partial_s\kappa)^2\,\mathrm{d}s\leq 0, & \text{for SDF}.
	\end{cases}
\end{equation}
Hence, both flows exhibit perimeter decay, a property also known as energy dissipation.

A pivotal reformulation of \eqref{eq1.1} is due to Barrett, Garcke and N\"urnberg (BGN) \cite{2007JCPBGN}. Let $\mathbf{X}(\cdot,t):\mathbb{I}=[0,1]\to\mathbb{R}^2$ parametrise $\Gamma(t)$. In terms of the variables $(\mathbf{X},\kappa)$, the two flows can be expressed as
\begin{equation}\label{BGN}
	\begin{aligned}
		\partial_t\mathbf{X}\cdot\mathbf{n}&=
		\begin{cases}
			-\kappa, & \text{for CSF},\\
			\partial_{ss}\kappa, & \text{for SDF},
		\end{cases}\\
		\kappa\mathbf{n}&=-\partial_{ss}\mathbf{X}.
	\end{aligned}
\end{equation}
The parametric finite element method (PFEM) built on \eqref{BGN} enjoys favourable tangential mesh redistribution and energy stability \cite{2007JCPBGN,2020HNABGN}. Nevertheless, mesh distortion persists in BGN-based schemes, and reducing the step size may even result in further mesh deterioration \cite{24SISCDuanLi}. Poor mesh quality can lead to numerical breakdown even when the evolving geometry remains smooth. This motivates structure-preserving schemes that keep the mesh quality under control.

Bao and Zhao \cite{21SINUMBao} proposed a first-order structure-preserving PFEM for surface diffusion, using a time-weighted normal built from two consecutive discrete interfaces to conserve the enclosed area or volume exactly while dissipating energy. The idea has since been carried to other geometric evolutions \cite{23NMPDEBao,2024NMBao,2025MCBao}, and Duan \cite{24SISCDuan,25SINUMduan} obtained a mesh-preserving, energy-stable method for evolving surfaces via a modified harmonic-map heat flow.

High-order methods for geometric flows have likewise been studied. Garcke et al. \cite{2025JCPG} developed arbitrary-degree isoparametric finite elements for mean curvature flow and surface diffusion. For time discretisation, Jiang et al. proposed higher-order BGN-based schemes, a Crank--Nicolson--leapfrog method \cite{2024JCPCN}, BDF$k$ schemes \cite{2024SISCBDFk} and a predictor-corrector method \cite{2025JCPPC}, while error estimates have been derived for several geometric flows \cite{2022NMLi,2019NMLubich,2021NMLubich,26LiarXiv}. These schemes, however, generally come without a theoretical guarantee of structure preservation.

Several high-order structure-preserving methods have since appeared. Garcke et al. \cite{2025SISCLagrange} enforced area/volume conservation and energy dissipation through Lagrange multipliers in higher-order time discretisations; Pan et al. \cite{2026Pan} constructed second-order structure-preserving PFEMs from exact geometric identities along a quadratic-in-time path; and Zhang et al. \cite{2026ZGH} reached arbitrary order via a dual-MDR formulation with continuous Petrov--Galerkin time stepping. Further related work includes \cite{2025JCPGaoLi,2025JCPGaoY,2025CiCPLiM}.

Exact mesh equidistribution has nonetheless received little attention, and combining it with structure preservation is particularly challenging. A general framework for geometric flows of curves that simultaneously delivers exact mesh equidistribution, arbitrarily high-order temporal accuracy and energy stability is still lacking.

Against this background, Runge--Kutta (RK) time discretisations are attractive: they reach high order and preserve structure within a single framework, and they can accommodate exact mesh equidistribution. RK methods are self-starting, need no historical data, and admit adaptive stepping through embedded error estimators; their order can be raised by adding stages, without the zero-stability limits of linear multistep methods \cite{1996Hairer}. Regarding structure preservation, symplectic RK schemes preserve the symplectic structure of Hamiltonian systems \cite{2010FengKang,Hairer} and maintain conserved quantities in various conservative systems \cite{2023LiXJCP,2023AdvZhang}, while algebraically stable RK schemes are widely used to ensure energy dissipation in dissipative systems \cite{2019SISCAkrivis,26BaoarXiv,2020JCPGYZ}.

In this work we develop a class of high-order, mesh-equidistributing and energy-stable RK methods for curve geometric flows under the parametric finite element approximation. The construction applies algebraically stable RK methods to the semi-discrete BGN schemes and then recasts the result in an equivalent fully discrete form; from this form, mesh equidistribution and energy stability are established rigorously. Algebraically stable Radau IIA and Lobatto IIIC methods give arbitrarily high temporal order, and a tailored damped Newton iteration solves the resulting fully implicit nonlinear systems. Our contributions are:
\begin{enumerate}[label=\(\bullet\)]
	\item \textbf{Exact mesh equidistribution.} The proposed schemes attain exact mesh equidistribution from the first time step, independently of the initial mesh distribution, whereas classical BGN-type schemes approach equidistribution only asymptotically, after a transient period.
	
	\item \textbf{Energy stability.} Exploiting the mesh-equidistributing reformulation, we establish the energy stability of algebraically stable RK methods for geometric flows of curves, without introducing flow maps or  auxiliary variables.
	
	\item \textbf{Arbitrarily high-order accuracy in time.} Employing algebraically stable Radau IIA and Lobatto IIIC methods yields a family of schemes with arbitrarily high temporal order (second to fifth in our implementation) while retaining exact mesh equidistribution and energy stability.
\end{enumerate}

The paper is organised as follows. Section~\ref{Section2} discretises the classical BGN formulation in space by PFEM. Section~\ref{Section3} introduces  algebraically stable RK methods for time stepping. Section~\ref{Section4} derives the equivalent fully discrete formulation and proves mesh equidistribution and energy stability. Section~\ref{Section5} gives the damped Newton iteration and implementation details. Section~\ref{Section6} reports numerical experiments, and Section~\ref{Section7} concludes.

\section{Weak formulation and spatial discretization}\label{Section2}
We now discretize the classical BGN formulation \eqref{BGN} for both CSF and SDF in space using a PFEM.

Let $\mathbb{I}=[0,1]$ be split into $N\ge 3$ subintervals $I_j=[\rho_{j-1},\rho_j]$, $j=1,\dots,N$, and write $h=\max_j|\rho_j-\rho_{j-1}|$ for the mesh size. On the evolving curve $\Gamma(t)=\mathbf{X}(\mathbb{I})$ we use the space
\begin{equation}
	L^2(\mathbb{I}) := \Bigl\{ u:\mathbb{I}\to\mathbb{R} \;\Big|\;  \int_{\Gamma(t)} |u(s)|^2\,\mathrm{d}s=\int_{\mathbb{I}}|u\circ\mathbf{X}(\rho)|^2\,|\partial_\rho\mathbf{X}|\,\mathrm{d}\rho<+\infty \Bigr\},
\end{equation}
 with the inner product
\begin{equation}\label{eq2.2}
	(u,v)_{\Gamma}:=\int_{\Gamma(t)}u(s)v(s)\,\mathrm{d}s=\int_{\mathbb{I}}(u\circ\mathbf{X}(\rho))(v\circ\mathbf{X}(\rho))\,|\partial_\rho\mathbf{X}|\,\mathrm{d}\rho, \quad u,v\in L^2(\mathbb{I}),
\end{equation}
and, over the reference domain, the Sobolev space $	H^1(\mathbb{I}):=\bigl\{u:\mathbb{I}\rightarrow\mathbb{R}\;\big|\;u\in L^2(\mathbb{I}),\;\partial_\rho u\in L^2(\mathbb{I})\bigr\}$.
The periodic piecewise-linear finite element space is then
\begin{equation}\nonumber
	V^h := \bigl\{ u\in C(\mathbb{I}) : u|_{I_j}\ \text{linear},\ j=1,\dots,N,\ u(\rho_0)=u(\rho_N) \bigr\} \subseteq H^1(\mathbb{I}).
\end{equation}

For a polygonal curve $\Gamma^h=\mathbf{X}^h(\mathbb{I})\in[V^h]^2$ the inner product \eqref{eq2.2} is replaced by its mass-lumped version, computed with the composite trapezoidal rule:
\begin{equation}\label{lumped_inner}
	(u,v)_{\Gamma^h}^h := \frac12 \sum_{j=1}^N |\mathbf{h}_j| \bigl[ (u\cdot v)(\rho_j^-) + (u\cdot v)(\rho_{j-1}^+) \bigr],
\end{equation}
where $\mathbf{h}_j:=\mathbf{X}^h(\rho_j,t)-\mathbf{X}^h(\rho_{j-1},t)$ is the $j$-th edge vector and $u(\rho_j^{\pm})=\lim_{\rho\to\rho_j^{\pm}}u(\rho)$ denotes the one-sided limits for functions that may be discontinuous at the nodes.

Integrating by parts and using the periodicity of the closed curve gives the semidiscrete weak form of \eqref{BGN}. Starting from an initial closed curve $\Gamma^h(0)=\mathbf{X}^h(\cdot,0)\in[V^h]^2$ with a clockwise parametrization, we look for the evolving curve $\mathbf{X}^h(\cdot,t)\in[V^h]^2$ and its curvature $\kappa^h(\cdot,t)\in V^h$ such that
\begin{subequations}\label{eqCSFSDF}
	\begin{numcases}{}
		\bigl(\partial_t\mathbf{X}^h\cdot\mathbf{n}^h,\varphi^h\bigr)_{\Gamma^h}^h + \bigl(\kappa^h,\varphi^h\bigr)_{\Gamma^h}^h =0, & \text{for CSF}, \label{eqCSF}\\[1mm]
		\bigl(\partial_t\mathbf{X}^h\cdot\mathbf{n}^h,\varphi^h\bigr)_{\Gamma^h}^h + \bigl(\partial_s\kappa^h,\partial_s\varphi^h\bigr)_{\Gamma^h} =0, & \text{for SDF}, \label{eqSDF}
	\end{numcases}
	\begin{equation}\label{eqCurvature}
		\bigl(\kappa^h,\mathbf{n}^h\cdot\boldsymbol{\omega}^h\bigr)_{\Gamma^h}^h - \bigl(\partial_s\mathbf{X}^h,\partial_s\boldsymbol{\omega}^h\bigr)_{\Gamma^h} =0,
	\end{equation}
\end{subequations}
for all $\varphi^h\in V^h$ and $\boldsymbol{\omega}^h\in[V^h]^2$. The outward unit normal $\mathbf{n}^h$ is piecewise constant,
\begin{equation}\nonumber
	\mathbf{n}^h|_{I_j} = -\,\frac{\mathbf{h}_j^\perp}{|\mathbf{h}_j|}, \quad j=1,\dots,N,
\end{equation}
with $(\cdot)^\perp$ the clockwise rotation by $\pi/2$, and the arc-length derivative on $I_j$ is approximated by
\begin{equation}\nonumber
	\partial_s f|_{I_j}=\frac{\partial_\rho f}{|\partial_\rho\mathbf{X}^h|}\bigg|_{I_j}=\frac{(\rho_j-\rho_{j-1})\,\partial_\rho f|_{I_j}}{|\mathbf{h}_j|}.
\end{equation}
As shown in \cite{2007JCPBGN,2020HNABGN}, the semidiscrete schemes \eqref{eqCSFSDF} yield asymptotically equidistributed meshes, provided the vertices are not locally parallel.

\section{Algebraically stable RK temporal discretization}\label{Section3}
RK methods combine favourable stability with high-order accuracy, which makes them a standard tool for the numerical solution of differential equations \cite{1996Hairer}.  Here we advance the semidiscrete CSF and SDF systems \eqref{eqCSFSDF} in time with algebraically stable RK schemes. A stiffly accurate $q$-stage algebraically stable RK method is specified by its Butcher tableau
\begin{equation}\label{eq3.1}
	\begin{array}{c|c}
		\mathbf{c} & \mathbf{A} \\ \hline
		& \mathbf{b}^{T}
	\end{array}
	=
	\begin{array}{c|cccc}
		c_1 & a_{11} & a_{12} & \cdots & a_{1q} \\
		c_2 & a_{21} & a_{22} & \cdots & a_{2q} \\
		\vdots & \vdots & \vdots & \ddots & \vdots \\
		c_q & a_{q1} & a_{q2} & \cdots & a_{qq} \\ \hline
		& b_1 & b_2 & \cdots & b_q
	\end{array},
\end{equation}
whose coefficients satisfy the consistency relation $c_i=\sum_{j=1}^{q}a_{ij}$ and the stiff accuracy condition \cite{1996Hairer} $a_{qi}=b_i$, $i=1,\dots,q$. Algebraic stability further requires $b_i\ge 0$ for all $i$, together with positive semidefiniteness of the matrix $\mathcal{M}=(M_{ij})_{i,j=1}^q$ given by
\begin{equation}\label{AS}
	M_{ij}=b_i a_{ij}+b_j a_{ji}-b_i b_j,
\end{equation}
i.e.\ $\mathcal{M}\succeq 0$.

Let $\tau$ be the time-step size, $t_m=m\tau$, and $t_{m,i}=t_m+c_i\tau$ the intermediate stage times. We write $\mathbf{X}^{m,i}$, $\boldsymbol{\Phi}^{m,i}$, and $\kappa^{m,i}$ for the numerical approximations to $\mathbf{X}(\cdot,t_{m,i})$, $\partial_t\mathbf{X}(\cdot,t_{m,i})$, and $\kappa(\cdot,t_{m,i})$, respectively. Applying the RK method \eqref{eq3.1} to \eqref{eqCSFSDF} gives the stage equations
\begin{equation}\label{eq3.3}
	\mathbf{X}^{m,i}=\mathbf{X}^{m}+\tau\sum_{j=1}^{q}a_{ij}\boldsymbol{\Phi}^{m,j},\qquad i=1,\dots,q.
\end{equation}
At each stage $i$ we seek $\mathbf{X}^{m,i},\boldsymbol{\Phi}^{m,i}\in[V^h]^2$ and $\kappa^{m,i}\in V^h$ satisfying \eqref{eq3.3} together with the weak form corresponding to CSF or SDF:
\begin{subequations}\label{eq3.4}
	\begin{numcases}{\hspace{3em}}
		\bigl( \boldsymbol{\Phi}^{m,i}\cdot\mathbf{n}^{m,i},\,\varphi^h \bigr)_{\Gamma^{m,i}}^h + \bigl(\kappa^{m,i},\,\varphi^h \bigr)_{\Gamma^{m,i}}^h =0, & \text{for CSF}, \label{eq3.4a}\\[1mm]
		\bigl( \boldsymbol{\Phi}^{m,i}\cdot\mathbf{n}^{m,i},\,\varphi^h \bigr)_{\Gamma^{m,i}}^h + \bigl( \partial_s^{m,i}\kappa^{m,i},\,\partial_s^{m,i}\varphi^h \bigr)_{\Gamma^{m,i}} =0, & \text{for SDF}, \label{eq3.4b}
	\end{numcases}
	\begin{equation}\label{eq3.4c}
		\bigl( \kappa^{m,i},\,\mathbf{n}^{m,i}\cdot\boldsymbol{\omega}^h \bigr)_{\Gamma^{m,i}}^h - \bigl( \partial_s^{m,i}\mathbf{X}^{m,i},\,\partial_s^{m,i}\boldsymbol{\omega}^h \bigr)_{\Gamma^{m,i}} =0,
	\end{equation}
\end{subequations}
for all $\varphi^h\in V^h$ and $\boldsymbol{\omega}^h\in[V^h]^2$. Here $\Gamma^{m,i}=\mathbf{X}^{m,i}(\mathbb{I})$, $\mathbf{n}^{m,i}$ denotes the outward unit normal on $\mathbf{X}^{m,i}$, and $\partial_s^{m,i}f=|\partial_\rho\mathbf{X}^{m,i}|^{-1}\partial_\rho f$. The solution is then advanced by
\begin{equation}\label{eq3.6}
	\mathbf{X}^{m+1}=\mathbf{X}^{m}+\tau\sum_{i=1}^{q}b_{i}\boldsymbol{\Phi}^{m,i}.
\end{equation}
The curvature at the new level is determined by
\begin{equation}\label{eqka}
	\bigl( \kappa^{m+1},\mathbf{n}^{m+1}\cdot\boldsymbol{\omega}^h \bigr)_{\Gamma^{m+1}}^h - \bigl( \partial_s\mathbf{X}^{m+1},\,\partial_s^{m+1}\boldsymbol{\omega}^h \bigr)_{\Gamma^{m+1}} = 0,
	\qquad\forall\, \boldsymbol{\omega}^h \in [V^h]^2,
\end{equation}
which is solved efficiently by a least-squares procedure. In practice the stiff-accuracy relation $a_{qi}=b_i$ ($i=1,\dots,q$) collapses \eqref{eq3.6} to
\begin{equation}\label{eq3.7}
	\mathbf{X}^{m+1}=\mathbf{X}^{m,q},\qquad \kappa^{m+1}=\kappa^{m,q}.
\end{equation}

The experiments below rely mainly on two families of high-order algebraically stable RK methods, Radau~IIA and Lobatto~IIIC, whose Butcher tableaux are listed in Appendix~\ref{appendixA}.  Both are stiffly accurate \cite{1996Hairer}, which makes them well suited to stiff geometric evolutions.
\begin{rek}
	Because the fully implicit RK discretization couples all stages, it leads to a strongly nonlinear algebraic system. Section~\ref{Section4} recasts the scheme in an equivalent form, and Section~\ref{Section5} devises a tailored iteration that solves the resulting system efficiently.
\end{rek}

\section{Exact mesh equidistribution and energy stability}\label{Section4}
Motivated by the reformulation introduced by Barrett, Garcke, and N\"urnberg for first-order fully implicit schemes of planar curves \cite{2011BGN}, we derive an equivalent formulation of the fully discrete stage equations \eqref{eq3.4} for both CSF and SDF. The resulting schemes retain both mesh equidistribution and energy stability.

\subsection{Reformulation of the first-order fully implicit BGN scheme}\label{subsec4.1}

We start from the first-order fully implicit discretization of the semidiscrete system \eqref{eqCSFSDF}. For $m\ge 0$, we seek $\bigl(\mathbf{X}^{m+1},\kappa^{m+1}\bigr)\in[V^h]^2\times V^h$ such that
\begin{subequations}\label{eq4.1}
	\begin{numcases}{}
		\begin{aligned}
			&\Bigl( \frac{\mathbf{X}^{m+1}-\mathbf{X}^m}{\tau},\;
			\varphi^h \mathbf{n}^{m+1} \Bigr)_{\Gamma^{m+1}}^h\\[2mm]
			&\qquad\qquad + \bigl( \kappa^{m+1},\; \varphi^h
			\bigr)_{\Gamma^{m+1}}^h=0,
		\end{aligned}
		& \text{for CSF}, \label{eq4.1a}\\[2mm]
		\begin{aligned}
			&\Bigl( \frac{\mathbf{X}^{m+1}-\mathbf{X}^m}{\tau},\;
			\varphi^h \mathbf{n}^{m+1} \Bigr)_{\Gamma^{m+1}}^h\\[2mm]
			&\qquad\qquad + \bigl( \partial_s^{m+1}\kappa^{m+1},\;
			\partial_s^{m+1}\varphi^h
			\bigr)_{\Gamma^{m+1}}=0,
		\end{aligned}
		& \text{for SDF}, \label{eq4.1b}
	\end{numcases}
	\begin{equation}\label{eq4.1c}
		\bigl( \kappa^{m+1},\;
		\mathbf{n}^{m+1}\cdot\boldsymbol{\omega}^h
		\bigr)_{\Gamma^{m+1}}^h
		- \bigl( \partial_s^{m+1}\mathbf{X}^{m+1},\;
		\partial_s^{m+1}\boldsymbol{\omega}^h
		\bigr)_{\Gamma^{m+1}}
		=0,
	\end{equation}
\end{subequations}
for all $\varphi^h\in V^h$ and $\boldsymbol{\omega}^h\in[V^h]^2$, where $\mathbf{n}^{m+1}$ is the unit outward normal on $\mathbf{X}^{m+1}$ and $\partial_s^{m+1}f=|\partial_\rho\mathbf{X}^{m+1}|^{-1}\partial_\rho f$.

Solving \eqref{eq4.1} by Newton's method typically produces a singular Jacobian and loss of convergence, whereas fixed point iteration converges far too slowly to be practical. To bypass both obstructions, Barrett, Garcke and N\"urnberg~\cite{2011BGN} proposed an equivalent reformulation: one seeks $\bigl(\mathbf{X}^{m+1},\kappa^{m+1}\bigr)\in[V^h]^2\times V^h$ such that
\begin{subequations}\label{eq4.2}
	\begin{numcases}{}
		\begin{aligned}
			&\Bigl( \frac{\mathbf{X}^{m+1}-\mathbf{X}^m}{\tau},\;
			-(\partial_\rho\mathbf{X}^{m+1})^\perp\varphi^h
			\Bigr)_{\mathbb{I}}^h\\[2mm]
			&\qquad\qquad
			+ L^{m+1}\bigl( \kappa^{m+1},\; \varphi^h
			\bigr)_{\mathbb{I}}^h=0,
		\end{aligned}
		& \text{for CSF}, \label{eq4.2a}\\[2mm]
		\begin{aligned}
			&\Bigl( \frac{\mathbf{X}^{m+1}-\mathbf{X}^m}{\tau},\;
			-(\partial_\rho\mathbf{X}^{m+1})^\perp\varphi^h
			\Bigr)_{\mathbb{I}}^h\\[2mm]
			&\qquad\qquad
			+ \frac{1}{L^{m+1}}\bigl( \partial_\rho\kappa^{m+1},\;
			\partial_\rho\varphi^h \bigr)_{\mathbb{I}}=0,
		\end{aligned}
		& \text{for SDF}, \label{eq4.2b}
	\end{numcases}
	\begin{equation}\label{eq4.2c}
		\bigl( \kappa^{m+1},\;
		-(\partial_\rho\mathbf{X}^{m+1})^\perp
		\cdot\boldsymbol{\omega}^h \bigr)_{\mathbb{I}}^h
		- \frac{1}{L^{m+1}}\bigl( \partial_\rho\mathbf{X}^{m+1},\;
		\partial_\rho\boldsymbol{\omega}^h \bigr)_{\mathbb{I}}
		=0,
	\end{equation}
\end{subequations}
for all $\varphi^h\in V^h$ and $\boldsymbol{\omega}^h\in[V^h]^2$. Here $L^{m+1}=\int_{\mathbb{I}}|\partial_\rho\mathbf{X}^{m+1}|\,\mathrm{d}\rho$ is the perimeter, and the mass-lumped inner product on $\mathbb{I}$ is
\begin{equation}\label{Newproduct}
	(u,v)^h_{\mathbb I}
	=
	\frac12\sum_{j=1}^N\Delta\rho_j
	\bigl[
	(u\cdot v)(\rho_j^-)+(u\cdot v)(\rho_{j-1}^+)
	\bigr], \quad \forall\,u,v\in L^2(\mathbb{I}).
\end{equation}

Under mild assumptions, \eqref{eq4.2} is equivalent to the original nonlinear scheme \eqref{eq4.1}; moreover, every solution of \eqref{eq4.2} satisfies a strict mesh equidistribution property and therefore also solves \eqref{eq4.1}. In this sense the reformulation singles out a strictly equidistributed solution branch of the original problem; see~\cite{2011BGN} for details.

\subsection{Mesh equidistribution formulation for the RK discretization}\label{subsec4.2}
We now carry the same idea over to the intermediate-stage systems \eqref{eq3.4} and prove that the reformulated systems preserve exact mesh equidistribution and coincide with the original stage equations.

Since $\mathbf A=(a_{ij})_{i,j=1}^q$ is nonsingular for both Radau IIA and Lobatto IIIC methods, we denote its inverse by $\mathbf A^{-1}=(\widehat{a}_{ij})_{i,j=1}^q$.  Inverting the stage relation \eqref{eq3.3} gives the stage velocities in terms of the stage curves,
\begin{equation}\label{eq4.3}
	\mathbf{\Phi}^{m,i}=\frac{1}{\tau}\sum_{j=1}^{q}\widehat{a}_{ij}(\mathbf{X}^{m,j}-\mathbf{X}^m),\qquad i=1,\dots,q.
\end{equation}
For each stage we set $L^{m,i}=\int_{\mathbb{I}}|\partial_\rho\mathbf{X}^{m,i}|\,\mathrm{d}\rho$, the perimeter of $\Gamma^{m,i}$. Replacing the local metric factor by $L^{m,i}$ in the stage systems yields the following coupled nonlinear systems: for each $i=1,\dots,q$ we seek $\mathbf{X}^{m,i},\boldsymbol{\Phi}^{m,i}\in[V^h]^2$ and $\kappa^{m,i}\in V^h$ such that
\begin{subequations}\label{eq4.4}
	\begin{numcases}{\hspace{3.5em}}
		\begin{aligned}
			&\bigl( \mathbf{\Phi}^{m,i},\;
			-(\partial_\rho\mathbf{X}^{m,i})^\perp\varphi^h
			\bigr)_{\mathbb{I}}^h
			+ L^{m,i}\bigl(\kappa^{m,i},\;
			\varphi^h \bigr)_{\mathbb{I}}^h=0,
		\end{aligned}
		& \text{for CSF}, \label{eq4.4a}\\[2mm]
		\begin{aligned}
			&\bigl( \mathbf{\Phi}^{m,i},\;
			-(\partial_\rho\mathbf{X}^{m,i})^\perp\varphi^h
			\bigr)_{\mathbb{I}}^h
			+ \frac{1}{L^{m,i}}\bigl(
			\partial_\rho\kappa^{m,i},\;
			\partial_\rho\varphi^h \bigr)_{\mathbb{I}}=0,
		\end{aligned}
		& \text{for SDF}, \label{eq4.4b}
	\end{numcases}
	\begin{equation}\label{eq4.4c}
		\bigl( \kappa^{m,i},\;
		-(\partial_\rho\mathbf{X}^{m,i})^\perp
		\cdot\boldsymbol{\omega}^h \bigr)_{\mathbb{I}}^h
		- \frac{1}{L^{m,i}}\bigl(
		\partial_\rho\mathbf{X}^{m,i},\;
		\partial_\rho\boldsymbol{\omega}^h
		\bigr)_{\mathbb{I}}=0,
	\end{equation}
\end{subequations}
for all $\varphi^h\in V^h$ and $\boldsymbol{\omega}^h\in[V^h]^2$. The update and the curvature constraint remain those in~\eqref{eq3.6} and~\eqref{eqka}.

The following theorem reveals a key mesh equidistribution property of the reformulated schemes.

\begin{theorem}[Mesh equidistribution property]\label{thmME}
	Let $\mathbb{I}=[0,1]$ be uniformly partitioned by $\rho_j=j/N$, $j=0,\ldots,N$. For each $i=1,\ldots,q$, set $\mathbf{h}_j^{m,i}=\mathbf{X}^{m,i}(\rho_j)-\mathbf{X}^{m,i}(\rho_{j-1})$, with the periodic convention $\mathbf{h}_{N+1}^{m,i}=\mathbf{h}_1^{m,i}$. Suppose that $(\mathbf{X}^{m,i},\kappa^{m,i})\in[V^h]^2\times V^h$ satisfies the common curvature equation \eqref{eq4.4c}, i.e.,
	\begin{equation}\label{eq4.5}
		\bigl( \kappa^{m,i},\; -(\partial_\rho\mathbf{X}^{m,i})^\perp \cdot \boldsymbol{\omega}^h \bigr)_{\mathbb{I}}^h - \frac{1}{L^{m,i}}\bigl( \partial_\rho\mathbf{X}^{m,i},\; \partial_\rho\boldsymbol{\omega}^h \bigr)_{\mathbb{I}}=0,
		\quad \forall\,\boldsymbol{\omega}^h\in[V^h]^2,
	\end{equation}
	with $L^{m,i}>0$. Then, for both CSF and SDF, all edges of each stage curve have equal length:
	\begin{equation}
		|\mathbf{h}_{j+1}^{m,i}|=|\mathbf{h}_{j}^{m,i}|,
		\quad j=1,\ldots,N,\quad m\geq 0.
	\end{equation}
	In particular, when $a_{qi}=b_i$ for $i=1,\ldots,q$, the same property holds at every time level:
	\begin{equation}
		|\mathbf{h}_{j+1}^{m}|=|\mathbf{h}_{j}^{m}|,
		\quad j=1,\ldots,N,\quad m\geq1.
	\end{equation}
\end{theorem}

\begin{proof}
	Fix a node $\rho_j$ and take $\boldsymbol{\omega}^h=\varphi_j(\mathbf{h}_j^{m,i}+\mathbf{h}_{j+1}^{m,i})$, with $\varphi_j$ the periodic nodal basis function. By \eqref{Newproduct}, the first term of \eqref{eq4.5} reduces to
	\begin{equation}\label{eq4.7}
		\bigl( \kappa^{m,i},\; -(\partial_\rho\mathbf{X}^{m,i})^\perp \cdot \boldsymbol{\omega}^h \bigr)_{\mathbb{I}}^h
		=-\frac{\kappa^{m,i}(\rho_j)}{2}\bigl(\mathbf{h}_j^{m,i}+\mathbf{h}_{j+1}^{m,i} \bigr)^\perp\cdot\bigl(\mathbf{h}_j^{m,i}+\mathbf{h}_{j+1}^{m,i}\bigr)=0,
	\end{equation}
	since $(\mathbf{v}+\mathbf{w})^\perp\cdot(\mathbf{v}+\mathbf{w})=0$ for any $\mathbf{v},\mathbf{w}$.
	
	For the second term, uniformity gives $\Delta\rho_j=1/N$ and $\partial_\rho\mathbf{X}^{m,i}=N\mathbf{h}_j^{m,i}$ on $I_j$; the contributions of $I_j$ and $I_{j+1}$ then combine into
	\begin{equation}\label{eq4.8}
		\begin{aligned}
			\frac{1}{L^{m,i}}\bigl( \partial_\rho\mathbf{X}^{m,i},\; \partial_\rho\boldsymbol{\omega}^h \bigr)_{\mathbb{I}}
			&=\frac{N}{L^{m,i}}\left(\mathbf{h}_j^{m,i}-\mathbf{h}_{j+1}^{m,i} \right)\cdot\left(\mathbf{h}_j^{m,i}+\mathbf{h}_{j+1}^{m,i}\right)\\
			&=\frac{N}{L^{m,i}}\left(|\mathbf{h}_j^{m,i}|^2-|\mathbf{h}_{j+1}^{m,i}|^2 \right).
		\end{aligned}
	\end{equation}
	Inserting \eqref{eq4.7}--\eqref{eq4.8} into \eqref{eq4.5} and using $L^{m,i}>0$ yields $|\mathbf{h}_{j+1}^{m,i}|=|\mathbf{h}_{j}^{m,i}|$. Finally, $a_{qi}=b_i$ implies $\mathbf{X}^{m+1}=\mathbf{X}^{m,q}$, hence $|\mathbf{h}_{j+1}^{m+1}|=|\mathbf{h}_{j}^{m+1}|$.
\end{proof}

We use Theorem~\ref{thmME} to show, next, that the solutions of the reformulated systems \eqref{eq4.4} also satisfy the corresponding stage formulations \eqref{eq3.4}, for CSF and SDF alike.

\begin{lemma}\label{lem4.1}
	Let $\bigl(\mathbf{X}^{m,i},\kappa^{m,i}\bigr)\in[V^h]^2\times V^h$, $i=1,\ldots,q$, be the stage solutions of \eqref{eq4.4} for CSF or SDF. Then they also satisfy the corresponding original stage formulations \eqref{eq3.4}.
\end{lemma}

\begin{proof}
	By Theorem~\ref{thmME}, $|\mathbf h_j^{m,i}|=L^{m,i}/N$ on every element. Since the partition is uniform, $\Delta\rho_j=1/N$, and therefore
	\begin{equation}\label{eq4.14}
		|\partial_\rho\mathbf{X}^{m,i}|=\frac{|\mathbf{h}_{j}^{m,i}|}{\Delta\rho_j}=L^{m,i}, \quad \rho\in I_j.
	\end{equation}
	Thus the local metric factor in \eqref{eq3.4} may be replaced by the global length $L^{m,i}$ for both CSF and SDF, which is exactly the content of \eqref{eq4.4}.
\end{proof}

We now establish the equivalence between the reformulated and original RK formulations.

\begin{theorem}\label{thm4.3}
	Assume that $\mathbb{I}$ is uniformly partitioned and that the stage curves contain no degenerate elements. If the stage solutions of the original RK schemes \eqref{eq3.4} satisfy
	\begin{equation}\label{eq4.15}
		\frac{\mathbf{h}_{j+1}^{m,i}}{|\mathbf{h}_{j+1}^{m,i}|}
		\neq
		\frac{\mathbf{h}_j^{m,i}}{|\mathbf{h}_j^{m,i}|},
		\quad j=1,\ldots,N,\quad i=1,\ldots,q,
	\end{equation}
	i.e.\ adjacent edges have distinct unit tangents, then, for both CSF and SDF, the reformulated systems \eqref{eq4.4} are equivalent to the original stage systems \eqref{eq3.4}.
\end{theorem}

\begin{proof}
One direction is immediate: by Lemma~\ref{lem4.1}, every solution of \eqref{eq4.4} also satisfies \eqref{eq3.4}. It remains to prove the converse. Put $\mathbf{t}_j^{m,i}=\mathbf{h}_{j}^{m,i}/|\mathbf{h}_{j}^{m,i}|$ for $j=1,\dots,N$, with $\mathbf{t}_{N+1}^{m,i}=\mathbf{t}_{1}^{m,i}$. Choosing the test function $\boldsymbol{\omega}^h=\varphi_j(\mathbf{h}_j^{m,i}+\mathbf{h}_{j+1}^{m,i})$ in \eqref{eq3.4c} yields
	\begin{equation}
		\begin{aligned}
			\bigl( \partial_s^{m,i}\mathbf{X}^{m,i},\; \partial_s^{m,i}\boldsymbol{\omega}^h \bigr)_{\Gamma^{m,i}}
			&=\left(\mathbf{t}_j^{m,i}-\mathbf{t}_{j+1}^{m,i} \right)\cdot\left(\mathbf{h}_j^{m,i}+\mathbf{h}_{j+1}^{m,i}\right)\\
			&=\left(|\mathbf{h}_j^{m,i}|-|\mathbf{h}_{j+1}^{m,i}| \right)\left(1-\mathbf{t}_j^{m,i}\cdot\mathbf{t}_{j+1}^{m,i}\right).
		\end{aligned}
	\end{equation}
  Analogous to \eqref{eq4.7}, the first term of \eqref{eq3.4c} vanishes for this $\boldsymbol{\omega}^h$, thus
	\begin{equation}
		\bigl(|\mathbf{h}_j^{m,i}|-|\mathbf{h}_{j+1}^{m,i}| \bigr)\bigl(1-\mathbf{t}_j^{m,i}\cdot\mathbf{t}_{j+1}^{m,i}\bigr)=0.
	\end{equation}
	Condition~\eqref{eq4.15} makes the second factor non-zero, forcing $|\mathbf{h}_{j}^{m,i}|=|\mathbf{h}_{j+1}^{m,i}|$. Uniformity of the partition then gives $|\partial_\rho\mathbf{X}^{m,i}|=L^{m,i}$, so every solution of \eqref{eq3.4} also satisfies \eqref{eq4.4}.
\end{proof}

\begin{rek}
	By Theorem~\ref{thmME}, both the stage curves $\mathbf X^{m,i}$ and the updated curves $\mathbf X^{m+1}$ produced by \eqref{eq4.4} are equidistributed, independently of how the initial mesh is distributed. This is what lets the scheme resolve the long-time evolution of complex shapes without losing mesh quality.
\end{rek}

\subsection{Energy stability analysis}\label{subsec4.3}
We now prove energy stability of the algebraically stable RK schemes. The discrete energy of $\Gamma^m$ is taken to be its perimeter, $L^{m}=\int_{\mathbb{I}}|\partial_\rho\mathbf{X}^{m}|\,\mathrm{d}\rho$.

\begin{theorem}[Energy dissipation for CSF]\label{thmCSFES}
	Let $(\mathbf{X}^{m+1},\kappa^{m+1})$ be produced by an algebraically stable RK scheme whose stages are given by \eqref{eq4.4a} and \eqref{eq4.4c} and whose update is given by \eqref{eq3.6} and \eqref{eqka}. Then
	\begin{equation}
		L^{m+1}\leq L^m,\qquad m\geq 1.
	\end{equation}
	If in addition the initial curve is equidistributed, then $L^1\le L^0$.
\end{theorem}

\begin{proof}
	Introduce the discrete quadratic energy $\mathcal E_h(\mathbf X^m)=\frac{1}{2}\int_{\mathbb{I}}|\partial_\rho\mathbf{X}^{m}|^2\,\mathrm{d}\rho$. Substituting the update \eqref{eq3.6} and expanding,
\begin{equation}\nonumber
	\begin{aligned}
		\mathcal E_h(\mathbf X^{m+1})&=\frac{1}{2}\int_{\mathbb{I}}\Bigl(\partial_\rho\mathbf{X}^{m}+\tau\sum_{i=1}^{q}b_{i}\partial_\rho\boldsymbol{\Phi}^{m,i} \Bigr)\cdot \Bigl(\partial_\rho\mathbf{X}^{m}+\tau\sum_{i=1}^{q}b_{i}\partial_\rho\boldsymbol{\Phi}^{m,i} \Bigr) \,\mathrm{d}\rho\\
		&=\mathcal E_h(\mathbf X^{m})+\tau\sum_{i=1}^{q}b_{i}\int_{\mathbb{I}}\partial_\rho\mathbf{X}^{m}\cdot \partial_\rho\boldsymbol{\Phi}^{m,i}\,\mathrm{d}\rho\\
		&\quad+\frac{\tau^2}{2}\sum_{i,j=1}^{q}b_{i}b_{j}\int_{\mathbb{I}}\partial_\rho\boldsymbol{\Phi}^{m,i}\cdot \partial_\rho\boldsymbol{\Phi}^{m,j}\,\mathrm{d}\rho.
	\end{aligned}
\end{equation}
	Using the stage relation \eqref{eq3.3} to replace $\mathbf{X}^{m}$ by $\mathbf{X}^{m,i}-\tau\sum_{j}a_{ij}\boldsymbol{\Phi}^{m,j}$,
	\begin{equation}\label{eq4.19}
		\begin{aligned}
			\mathcal E_h(\mathbf X^{m+1})-\mathcal E_h(\mathbf X^{m})
			&=\tau\sum_{i=1}^{q}b_{i}\int_{\mathbb{I}}\partial_\rho\mathbf{X}^{m,i}\cdot \partial_\rho\boldsymbol{\Phi}^{m,i}\,\mathrm{d}\rho\\
			&\quad-\tau^2\sum_{i,j=1}^{q}b_{i}a_{ij}\int_{\mathbb{I}}\partial_\rho\boldsymbol{\Phi}^{m,i}\cdot \partial_\rho\boldsymbol{\Phi}^{m,j}\,\mathrm{d}\rho\\
			&\quad+\frac{\tau^2}{2}\sum_{i,j=1}^{q}b_{i}b_{j}\int_{\mathbb{I}}\partial_\rho\boldsymbol{\Phi}^{m,i}\cdot \partial_\rho\boldsymbol{\Phi}^{m,j}\,\mathrm{d}\rho.
		\end{aligned}
	\end{equation}
	By symmetry of the double sum,
	\begin{equation}\label{eq4.20}
		\sum_{i,j=1}^{q}b_{i}a_{ij}\int_{\mathbb{I}}\partial_\rho\boldsymbol{\Phi}^{m,i}\!\cdot \partial_\rho\boldsymbol{\Phi}^{m,j}\,\mathrm{d}\rho
		=
		\sum_{i,j=1}^{q}b_{j}a_{ji}\int_{\mathbb{I}}\partial_\rho\boldsymbol{\Phi}^{m,i}\!\cdot \partial_\rho\boldsymbol{\Phi}^{m,j}\,\mathrm{d}\rho .
	\end{equation}
	Combining \eqref{eq4.19}--\eqref{eq4.20} with $\mathcal{M}\succeq 0$ (see \eqref{AS}) gives
	\begin{equation}\nonumber
		\begin{aligned}
			\mathcal E_h(\mathbf X^{m+1})-\mathcal E_h(\mathbf X^{m})
			&=\tau\sum_{i=1}^{q}b_{i}\int_{\mathbb{I}}\partial_\rho\mathbf{X}^{m,i}\cdot \partial_\rho\boldsymbol{\Phi}^{m,i}\,\mathrm{d}\rho\\
			&\quad-\frac{\tau^2}{2}\sum_{i,j=1}^{q}(b_{i}a_{ij}+b_{j}a_{ji}-b_ib_j)\int_{\mathbb{I}}\partial_\rho\boldsymbol{\Phi}^{m,i}\cdot \partial_\rho\boldsymbol{\Phi}^{m,j}\,\mathrm{d}\rho\\
			&\leq \tau\sum_{i=1}^{q}b_{i}\int_{\mathbb{I}}\partial_\rho\mathbf{X}^{m,i}\cdot \partial_\rho\boldsymbol{\Phi}^{m,i}\,\mathrm{d}\rho.
		\end{aligned}
	\end{equation}
	Next, for each stage $i$, choose $\varphi^h=\kappa^{m,i}$ in \eqref{eq4.4a} and $\boldsymbol{\omega}^h=\boldsymbol{\Phi}^{m,i}$ in \eqref{eq4.4c}; the common term cancels and yields
	\begin{equation}\nonumber
		\int_{\mathbb{I}}\partial_\rho\mathbf{X}^{m,i}\cdot \partial_\rho\boldsymbol{\Phi}^{m,i}\,\mathrm{d}\rho=-(L^{m,i})^2\int_{\mathbb{I}}(\kappa^{m,i})^2\,\mathrm{d}\rho.
	\end{equation}
	Since $b_i\ge 0$,
	\begin{equation}\label{eqdiff}
		\mathcal E_h(\mathbf X^{m+1})-\mathcal E_h(\mathbf X^{m})
		\le -\tau\sum_{i=1}^{q}b_{i}(L^{m,i})^2\bigl( \kappa^{m,i},\; \kappa^{m,i} \bigr)_{\mathbb{I}}^h\le 0,
	\end{equation}
	so that $\mathcal E_h(\mathbf X^{m+1})\le\mathcal E_h(\mathbf X^{m})$.
	For $m\geq 1$, combining Theorem~\ref{thmME} with \eqref{eq4.14} and using $a_{qi}=b_i$, we obtain $|\partial_\rho\mathbf{X}^m|=L^m$ on each $I_j$, which implies
	\begin{equation}\nonumber
		\mathcal E_h(\mathbf X^{m})=\frac{1}{2}\int_{\mathbb{I}}|\partial_\rho\mathbf{X}^{m}|^2\,\mathrm{d}\rho=\frac12(L^{m})^2,\qquad m\ge 1.
	\end{equation}
	Therefore $\tfrac12(L^{m+1})^2\le\tfrac12(L^m)^2$, i.e.\ $L^{m+1}\le L^m$ for $m\ge 1$. If the initial curve is equidistributed, then $|\partial_\rho\mathbf{X}^0|=L^0$ and $\mathcal E_h(\mathbf X^{0})=\tfrac12(L^0)^2$, which together with \eqref{eqdiff}  yields $L^1\le L^0$.
\end{proof}

An analogous energy dissipation result holds for SDF.

\begin{theorem}[Energy dissipation for SDF]\label{thmSDFES}
	Let $(\mathbf{X}^{m+1},\kappa^{m+1})$ be produced by an algebraically stable RK scheme whose stages are given by \eqref{eq4.4b} and \eqref{eq4.4c} and whose update is given by \eqref{eq3.6} and \eqref{eqka}. Then
	\begin{equation}
		L^{m+1}\leq L^m,\qquad m\geq 1,
	\end{equation}
	and $L^1\le L^0$ whenever the initial curve is equidistributed.
\end{theorem}
\begin{proof}
	The argument repeats that of Theorem~\ref{thmCSFES} verbatim, except that the stage test functions now combine \eqref{eq4.4b} (with $\varphi^h=\kappa^{m,i}$) and \eqref{eq4.4c} (with $\boldsymbol{\omega}^h=\boldsymbol{\Phi}^{m,i}$), giving $\bigl(\partial_\rho\mathbf{X}^{m,i},\,\partial_\rho\boldsymbol{\Phi}^{m,i}\bigr)_{\mathbb{I}}=-\bigl(\partial_\rho\kappa^{m,i},\,\partial_\rho\kappa^{m,i}\bigr)_{\mathbb{I}}$. In place of \eqref{eqdiff} one obtains
	\begin{equation}
		\mathcal E_h(\mathbf X^{m+1})-\mathcal E_h(\mathbf X^{m})\le-\tau\sum_{i=1}^{q}b_{i}\bigl( \partial_\rho\kappa^{m,i},\; \partial_\rho\kappa^{m,i} \bigr)_{\mathbb{I}}\le 0,
	\end{equation}
	and the rest is unchanged.
\end{proof}

\begin{rek}
	Generic RK schemes do not preserve geometric structure. Theorems~\ref{thmCSFES} and~\ref{thmSDFES} show that, once the equivalent form \eqref{eq4.4} is adopted, algebraic stability alone delivers $L^{m+1}\le L^m$ ($m\ge 1$) for both flows, with $L^1\le L^0$ guaranteed whenever the initial curve is equidistributed. In the experiments, the first-step dissipation generally appears even for non-equidistributed initial curves.
\end{rek}

\begin{rek}
	In contrast to many classical structure-preserving methods \cite{25SINUMduan,2025SISCLagrange,2025CiCPLiM}, the present schemes attain high-order accuracy, mesh equidistribution and energy stability simultaneously, without introducing additional flow maps or  auxiliary variables to ensure structure preservation.
\end{rek}

\section{The damped Newton method}\label{Section5}
The coupled nonlinear system is solved by a  damped Newton iteration, in which all RK stage unknowns are updated simultaneously. We describe the procedure for SDF only, the CSF case being analogous. Given the current iterates $\mathbf X_k^{m,i}$ and $\kappa_k^{m,i}$ ($i=1,\dots,q$) at step $k$, we solve for the Newton increments $\delta\mathbf X_k^{m,i}$ and $\delta\kappa_k^{m,i}$.

The stage velocities and curve lengths at the current iterate are
\begin{equation}\nonumber
	\mathbf\Phi_k^{m,i}
	=
	\frac{1}{\tau}
	\sum_{j=1}^{q}
	\widehat a_{ij}
	\left(\mathbf X_k^{m,j}-\mathbf X^m\right),
	\qquad
	L_k^{m,i}
	=
	\int_{\mathbb I}
	|\partial_\rho\mathbf X_k^{m,i}|\,\mathrm{d}\rho,
\end{equation}
and their directional derivatives in the increment directions are
\begin{equation}\nonumber
	\delta\mathbf\Phi_k^{m,i}
	=
	\frac{1}{\tau}\sum_{j=1}^{q}\widehat a_{ij}\delta\mathbf X_k^{m,j},
	\qquad
	\delta L_k^{m,i}
	=
	\int_{\mathbb I}
	\frac{\partial_\rho\mathbf X_k^{m,i}}
	{|\partial_\rho\mathbf X_k^{m,i}|}
	\cdot\partial_\rho\delta\mathbf X_k^{m,i}\,\mathrm{d}\rho.
\end{equation}

Linearising~\eqref{eq4.4b}--\eqref{eq4.4c} about all stage unknowns gives the Newton system: for each $i=1,\dots,q$, find $\delta\mathbf X_k^{m,i}\in[V^h]^2$ and $\delta\kappa_k^{m,i}\in V^h$ such that
\begin{subequations}\label{eq5.1}
	\begin{align}
		&
		\begin{aligned}
			&
			\left(
			\delta\mathbf\Phi_k^{m,i},
			-(\partial_\rho\mathbf X_k^{m,i})^\perp\varphi^h
			\right)_{\mathbb I}^h
			+
			\left(
			\mathbf\Phi_k^{m,i},
			-(\partial_\rho\delta\mathbf X_k^{m,i})^\perp
			\varphi^h
			\right)_{\mathbb I}^h
			\\
			&\quad+
			\frac{1}{L_k^{m,i}}
			\left(
			\partial_\rho\delta\kappa_k^{m,i},
			\partial_\rho\varphi^h
			\right)_{\mathbb I}
			-
			\frac{\delta L_k^{m,i}}{(L_k^{m,i})^2}
			\left(
			\partial_\rho\kappa_k^{m,i},
			\partial_\rho\varphi^h
			\right)_{\mathbb I}
			\\
			&=
			-
			\left(
			\mathbf\Phi_k^{m,i},
			-(\partial_\rho\mathbf X_k^{m,i})^\perp\varphi^h
			\right)_{\mathbb I}^h
			-
			\frac{1}{L_k^{m,i}}
			\left(
			\partial_\rho\kappa_k^{m,i},
			\partial_\rho\varphi^h
			\right)_{\mathbb I},
			\quad \forall\,\varphi^h\in V^h,
		\end{aligned}
		\label{eq5.1a}
		\\[3mm]
		&
		\begin{aligned}
			&
			\left(
			\delta\kappa_k^{m,i},
			-(\partial_\rho\mathbf X_k^{m,i})^\perp
			\cdot\boldsymbol\omega^h
			\right)_{\mathbb I}^h
			+
			\left(
			\kappa_k^{m,i},
			-(\partial_\rho\delta\mathbf X_k^{m,i})^\perp
			\cdot\boldsymbol\omega^h
			\right)_{\mathbb I}^h
			\\
			&\quad-
			\frac{1}{L_k^{m,i}}
			\left(
			\partial_\rho\delta\mathbf X_k^{m,i},
			\partial_\rho\boldsymbol\omega^h
			\right)_{\mathbb I}
			+
			\frac{\delta L_k^{m,i}}{(L_k^{m,i})^2}
			\left(
			\partial_\rho\mathbf X_k^{m,i},
			\partial_\rho\boldsymbol\omega^h
			\right)_{\mathbb I}
			\\
			&=
			-
			\left(
			\kappa_k^{m,i},
			-(\partial_\rho\mathbf X_k^{m,i})^\perp
			\cdot\boldsymbol\omega^h
			\right)_{\mathbb I}^h
			+
			\frac{1}{L_k^{m,i}}
			\left(
			\partial_\rho\mathbf X_k^{m,i},
			\partial_\rho\boldsymbol\omega^h
			\right)_{\mathbb I},
			\quad \forall\,\boldsymbol\omega^h\in[V^h]^2.
		\end{aligned}
		\label{eq5.1b}
	\end{align}
\end{subequations}
The $q$ stages are coupled through the velocity increments $\delta\mathbf\Phi_k^{m,i}$, since each depends on the position increments at every stage; the Newton direction is therefore computed by assembling and solving the full system as one block.

With the increments at hand, all stages are advanced together,
\[
\begin{aligned}
	\mathbf X_{k+1}^{m,i}
	=
	\mathbf X_k^{m,i}
	+\alpha_k\delta\mathbf X_k^{m,i},\qquad
	\kappa_{k+1}^{m,i}
	=
	\kappa_k^{m,i}
	+\alpha_k\delta\kappa_k^{m,i},
	\qquad i=1,\ldots,q,
\end{aligned}
\]
where the damping factor $\alpha_k\in(0,1]$ is chosen by backtracking line search so as to enforce a sufficient decrease of the residual.

To monitor convergence, we gather the finite element coefficient vectors of all stage unknowns into
\[
\mathbf Z_k
=\left(
\mathbf X_k^{m,1},\kappa_k^{m,1},
\ldots,
\mathbf X_k^{m,q},\kappa_k^{m,q}
\right)^T
\in\mathbb R^{3Nq},
\]
and write $\mathcal R(\mathbf Z_k)\in\mathbb R^{3Nq}$ for the assembled nonlinear residual of~\eqref{eq5.1}. The iteration stops once
\[
\left\|\mathcal R(\mathbf Z_k)\right\|_2
\leq \mathrm{tol},
\qquad \mathrm{tol}=10^{-10}.
\]
Let $k_*$ be the first index at which this test is satisfied; the accepted stage solutions are
\[
\mathbf X^{m,i}=\mathbf X_{k_*}^{m,i},\quad
\kappa^{m,i}=\kappa_{k_*}^{m,i},\quad
\mathbf\Phi^{m,i}
=\frac{1}{\tau}\sum_{j=1}^q\widehat a_{ij}
(\mathbf X_{k_*}^{m,j}-\mathbf X^m),
\]
and the new time level is obtained by stiff accuracy,
\[
\mathbf{X}^{m+1}=\mathbf{X}^{m,q},\qquad \kappa^{m+1}=\kappa^{m,q}.
\]
In the implementation a small diagonal regularisation is added to the Newton Jacobian to stabilise the linear solve.

\begin{rek}
	The initial guesses for the stage positions and curvatures can be supplied in three ways: a semi-implicit BGN1 predictor~\cite{2007SISCBGN,2007JCPBGN} evaluated at the stage times $t_m+c_i\tau$; the solution from the previous time step, used verbatim; or an interpolant built from that previous solution.
\end{rek}

\begin{rek}
A direct Newton iteration on the original fully implicit RK system often diverges, owing to the strong geometric nonlinearity. We therefore adopt the equivalent reformulation of Barrett, Garcke, and N\"urnberg~\cite{2011BGN}, which replaces the local metric factor by the global curve length; this changes neither the discrete scheme nor its solutions, but makes the nonlinear solve substantially more robust. While they devised this reformulation for \emph{first-order} fully implicit schemes for planar curves, we extend it to the high-order RK setting and solve all stages simultaneously by a damped Newton iteration. This extension is nontrivial: it is what makes the proposed arbitrary high-order algebraically stable schemes tractable, while preserving exact equivalence to the original discrete system.
\end{rek}

\section{Numerical experiments}\label{Section6}
We now report a series of numerical experiments, intended to check the high-order convergence, the mesh equidistribution, the energy stability and the efficiency of the proposed schemes. All computations are carried out in FreeFem++ 4.14, and the figures are prepared with MATLAB R2018a. Two families of high-order algebraically stable RK methods are used throughout:
\begin{enumerate}[label=\(\bullet\)]
	\item the $q$-stage Radau~IIA methods \cite{1996Hairer}, of order $2q-1$, for $q=2,3$;
	\item the $q$-stage Lobatto~IIIC methods \cite{1996Hairer}, of order $2q-2$, for $q=2,3$,
\end{enumerate}
whose Butcher tableaux are collected in Appendix~\ref{appendixA}. For comparison we also run three classical BGN schemes:
\begin{enumerate}[label=\(\bullet\)]
	\item BGN1: the first-order Euler scheme \cite{2007SISCBGN,2007JCPBGN};
	\item BGN-PC: the second-order predictor-corrector scheme \cite{2025JCPPC};
	\item BGN-BDF2: the second-order backward differentiation formula scheme \cite{2024SISCBDFk}.
\end{enumerate}

\begin{table}[!htbp]
	\caption{Manifold errors and observed convergence orders of the 2-stage second-order Lobatto IIIC method for CSF at different time instants, using initial data \eqref{eq6.2} and the parameter relation $\tau=0.05h$.}
	\label{CSFLob2}
	\centering
	\renewcommand{\arraystretch}{1.4}
	\begin{tabular}{|c|cc|cc|cc|}
		\hline
		\multicolumn{7}{|c|}{Lobatto IIIC ($q=2$)}\\ \hline
		\multirow{2}{*}{$\tau$}
		& \multicolumn{2}{c|}{$T=0.05$}
		& \multicolumn{2}{c|}{$T=0.1$}
		& \multicolumn{2}{c|}{$T=0.5$}
		\\
		\cline{2-7}
		& $\mathcal{E}_{\mathcal{M}}$ & Order
		& $\mathcal{E}_{\mathcal{M}}$ & Order
		& $\mathcal{E}_{\mathcal{M}}$ & Order \\ \hline
		$1/400$  & 9.61E-2 & --   & 1.01E-1 & --   & 1.29E-1 & --   \\ \hline
		$1/800$  & 2.45E-2 & 1.97 & 2.58E-2 & 1.97 & 3.31E-2 & 1.96 \\ \hline
		$1/1600$ & 6.14E-3 & 2.00 & 6.48E-3 & 1.99 & 8.34E-3 & 1.99 \\ \hline
		$1/3200$ & 1.54E-3 & 2.00 & 1.62E-3 & 2.00 & 2.09E-3 & 2.00 \\ \hline
	\end{tabular}
\end{table}
\begin{table}[!htbp]
	\caption{Manifold errors and observed convergence orders of the 3-stage fourth-order Lobatto IIIC method for CSF at different time instants, using initial data \eqref{eq6.2} and the parameter relation $\tau=0.05h^{1/2}$.}
	\label{CSFLob3}
	\centering
	\renewcommand{\arraystretch}{1.4}
	\begin{tabular}{|c|cc|cc|cc|}
		\hline
		\multicolumn{7}{|c|}{Lobatto IIIC ($q=3$)}\\ \hline
		\multirow{2}{*}{$\tau$}
		& \multicolumn{2}{c|}{$T=0.05$}
		& \multicolumn{2}{c|}{$T=0.1$}
		& \multicolumn{2}{c|}{$T=0.5$}
		\\
		\cline{2-7}
		& $\mathcal{E}_{\mathcal{M}}$ & Order
		& $\mathcal{E}_{\mathcal{M}}$ & Order
		& $\mathcal{E}_{\mathcal{M}}$ & Order \\ \hline
		$1/80$  & 1.86E-1 & --   & 1.96E-1 & --   & 2.49E-1 & --   \\ \hline
		$1/160$ & 1.20E-2 & 3.95 & 1.26E-2 & 3.96 & 1.63E-2 & 3.93 \\ \hline
		$1/320$ & 7.51E-4 & 4.00 & 7.92E-4 & 3.99 & 1.02E-3 & 4.00 \\ \hline
		$1/640$ & 4.69E-5 & 4.00 & 4.95E-5 & 4.00 & 6.38E-5 & 4.00 \\ \hline
	\end{tabular}
\end{table}

\subsection{Curve-shortening flow}\label{subsec6.1}
Because the mesh nodes move tangentially, an error based on a fixed parametrisation is not meaningful. We therefore measure the discrepancy between two closed polygonal curves $\Gamma_1$ and $\Gamma_2$ by the reparametrisation-invariant manifold distance of \cite{2021IMAZhao}, also used in \cite{2024JCPCN}:
\begin{equation}
	\mathcal{M}(\Gamma_1,\Gamma_2)
	:= |(\Omega_1\setminus\Omega_2)\cup(\Omega_2\setminus\Omega_1)|
	=|\Omega_1|+|\Omega_2|-2|\Omega_1\cap\Omega_2|,
\end{equation}
where $\Omega_1$ and $\Omega_2$ are the bounded regions enclosed by $\Gamma_1$ and $\Gamma_2$.

For the convergence test the rate is estimated by comparing solutions on consecutive space-time refinement levels \cite{26BaoarXiv,21SINUMBao,2025SISCLagrange,2026JiangarXiv}. Writing the error and the associated order as
\begin{equation}\nonumber
	\mathcal{E}_{\mathcal{M}}(T,\tau_1,\tau_2):=\mathcal{M}\left(\Gamma_{h_1}^{T/\tau_1},\Gamma_{h_2}^{T/\tau_2}\right),
	\quad
	\mathrm{Order}
	:=\log\left(\frac{\mathcal{E}_{\mathcal{M}}(T,\tau_1,\tau_2)}
	{\mathcal{E}_{\mathcal{M}}(T,\tau_2,\tau_3)}\right)
	\bigg/
	\log\left(\frac{\tau_1}{\tau_2}\right),
\end{equation}
with $\Gamma_h^{T/\tau}:=\mathbf{X}_h^{T/\tau}(\mathbb{I})$, the steps are tied to the mesh size through $\tau_j=0.05(h_j)^{2/p}$, $p$ being the formal order of the scheme. We take $p=2,3,4,5$.

\begin{table}[!htbp]
	\caption{Manifold errors and observed convergence orders of the 2-stage third-order Radau IIA method for CSF at different time instants, using initial data \eqref{eq6.2} and the parameter relation $\tau=0.05h^{2/3}$.}
	\label{CSFRad2}
	\centering
	\renewcommand{\arraystretch}{1.4}
	\begin{tabular}{|c|cc|cc|cc|}
		\hline
		\multicolumn{7}{|c|}{Radau IIA ($q=2$)}\\ \hline
		\multirow{2}{*}{$\tau$}
		& \multicolumn{2}{c|}{$T=0.05$}
		& \multicolumn{2}{c|}{$T=0.1$}
		& \multicolumn{2}{c|}{$T=0.5$}
		\\
		\cline{2-7}
		& $\mathcal{E}_{\mathcal{M}}$ & Order
		& $\mathcal{E}_{\mathcal{M}}$ & Order
		& $\mathcal{E}_{\mathcal{M}}$ & Order \\ \hline
		$1/80$  & 6.46E-1 & --   & 6.77E-1 & --   & 8.69E-1 & --   \\ \hline
		$1/160$ & 7.75E-2 & 3.06 & 8.14E-2 & 3.06 & 1.04E-1 & 3.06 \\ \hline
		$1/320$ & 1.12E-2 & 2.79 & 1.18E-2 & 2.79 & 1.52E-2 & 2.77 \\ \hline
		$1/640$ & 1.39E-3 & 3.01 & 1.46E-3 & 3.02 & 1.88E-3 & 3.02 \\ \hline
	\end{tabular}
\end{table}

The initial curve is the ellipse
\begin{equation}\label{eq6.2}
	\mathbf{X}(\rho)=(2\cos (2\pi\rho),\sin (2\pi\rho)),\quad \rho\in\mathbb{I}=[0,1].
\end{equation}
Tables \ref{CSFLob2}--\ref{CSFLob3} show that the 2- and 3-stage Lobatto IIIC methods reach the expected second and fourth orders at all three times. The Radau IIA methods behave likewise: Tables \ref{CSFRad2}--\ref{CSFRad3} show third and fifth order for $q=2,3$. Together with the Lobatto IIIC results, this verifies the predicted orders $2q-1$ and $2q-2$ for both families.

\begin{table}[!htbp]
	\caption{Manifold errors and observed convergence orders of the 3-stage fifth-order Radau IIA method for CSF at different time instants, using initial data \eqref{eq6.2} and the parameter relation $\tau=0.05h^{2/5}$.}
	\label{CSFRad3}
	\centering
	\renewcommand{\arraystretch}{1.4}
	\begin{tabular}{|c|cc|cc|cc|}
		\hline
		\multicolumn{7}{|c|}{Radau IIA ($q=3$)}\\ \hline
		\multirow{2}{*}{$\tau$}
		& \multicolumn{2}{c|}{$T=0.05$}
		& \multicolumn{2}{c|}{$T=0.1$}
		& \multicolumn{2}{c|}{$T=0.5$}
		\\
		\cline{2-7}
		& $\mathcal{E}_{\mathcal{M}}$ & Order
		& $\mathcal{E}_{\mathcal{M}}$ & Order
		&  $\mathcal{E}_{\mathcal{M}}$ & Order \\ \hline
		$1/40$  & 1.18E-0 & --   & 1.24E-0 & --   & 1.54E-0 & --   \\ \hline
		$1/80$  & 4.93E-2 & 4.58 & 5.19E-2 & 4.58 & 6.66E-2 & 4.53 \\ \hline
		$1/160$ & 1.55E-3 & 4.99 & 1.64E-3 & 4.98 & 2.11E-3 & 4.98 \\ \hline
		$1/320$ & 4.85E-5 & 5.00 & 5.12E-5 & 5.00 & 6.59E-5 & 5.00 \\ \hline
	\end{tabular}
\end{table}

\begin{table}[!htbp]
	\caption{Comparison of manifold errors and corresponding runtimes for CSF at $T=0.1$, using three BGN-type schemes and the Radau IIA and Lobatto IIIC methods ($q=2,3$), with initial data \eqref{eq6.2} and $N=1000$.}
	\label{ComTime}
	\centering
	\renewcommand{\arraystretch}{1.4}
	\begin{tabular}{|c|c|c|c|}
		\hline
		Methods & $\tau$ & $\mathcal{M}\left( \Gamma_h^{T/\tau},\,\Gamma_{\text{ref}}(T)\right)$
		& Runtime (s)  \\ \hline
		BGN1 (first-order)
		& 1/2400 & 1.3607E-4 & 14.747 \\ \hline
		BGN-BDF2 (second-order)
		& 1/160  & 1.6618E-4 & 2.142  \\ \hline
		BGN-PC (second-order)
		& 1/50   & 1.1815E-4 & 1.084  \\ \hline
		Lobatto IIIC ($q=2$, second-order)
		& 1/60   & 1.4770E-4 & 4.016  \\ \hline
		Radau IIA ($q=2$, third-order)
		& 1/20   & 8.2752E-5 & 1.63   \\ \hline
		Lobatto IIIC ($q=3$, fourth-order)
		& 1/10   & 1.4431E-4 & 2.358  \\ \hline
		Radau IIA ($q=3$, fifth-order)
		& 1/10   & 7.4483E-5 & 2.482  \\ \hline
	\end{tabular}
\end{table}

To gauge efficiency, a reference solution $\Gamma_{\text{ref}}(T)$ is computed with the BGN-PC scheme \cite{2025JCPPC} using $\tau=1/10000$ and $N=10000$. Table \ref{ComTime} lists the manifold errors and runtimes at $T=0.1$. Owing to their high-order accuracy in time, the Radau IIA and Lobatto IIIC methods reach comparable errors with far larger time steps than the three BGN schemes; although fully implicit, their runtimes are therefore competitive with those of the linear BGN schemes.

Three quantities are monitored during the evolution: the relative area loss $\Delta A(t)$, the normalised perimeter $L(t)/L(0)$, and the mesh-distribution measure $\Psi(t)$,
\begin{equation}\nonumber
	\left.\Delta A(t)\right|_{t=t_m}
	=\frac{A^m-A^0}{A^0},
	\quad
	\left.\frac{L(t)}{L(0)}\right|_{t=t_m}
	=\frac{L^m}{L^0},
	\quad
	\left.\Psi(t)\right|_{t=t_m}
	=\frac{\max_j |\mathbf{h}_j^m|}{\min_j |\mathbf{h}_j^m|},\quad m\geq0,
\end{equation}
where $A^m$ and $L^m$ denote the enclosed area and perimeter of the polygonal curve $\mathbf{X}^m$.

\begin{figure}[!htbp]
	\centering
	\begin{minipage}[t]{0.33\linewidth}
		\centering
		\subfloat[Initial curve]{\includegraphics[width=4cm,height=3cm]{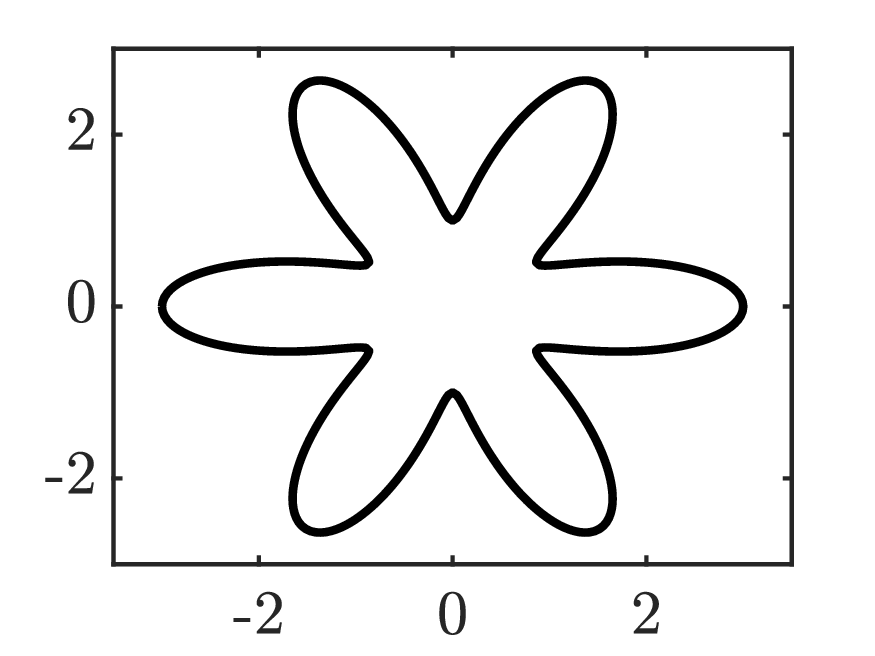}}
	\end{minipage}%
	\begin{minipage}[t]{0.33\linewidth}
		\centering
		\subfloat[$t=0.15$]{\includegraphics[width=4cm,height=3cm]{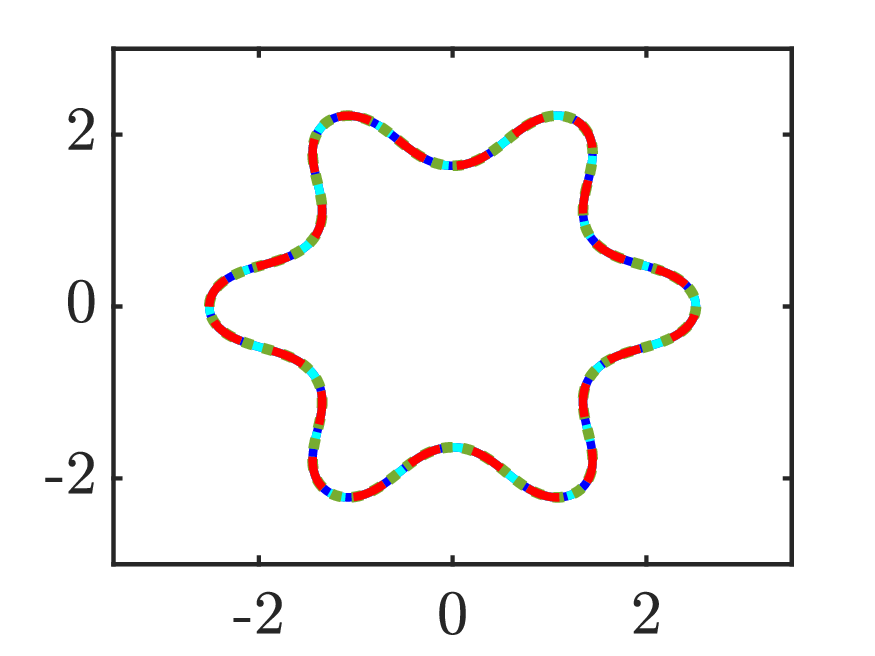}}
	\end{minipage}%
	\begin{minipage}[t]{0.33\linewidth}
		\centering
		\subfloat[$t=0.3$]{\includegraphics[width=4cm,height=3cm]{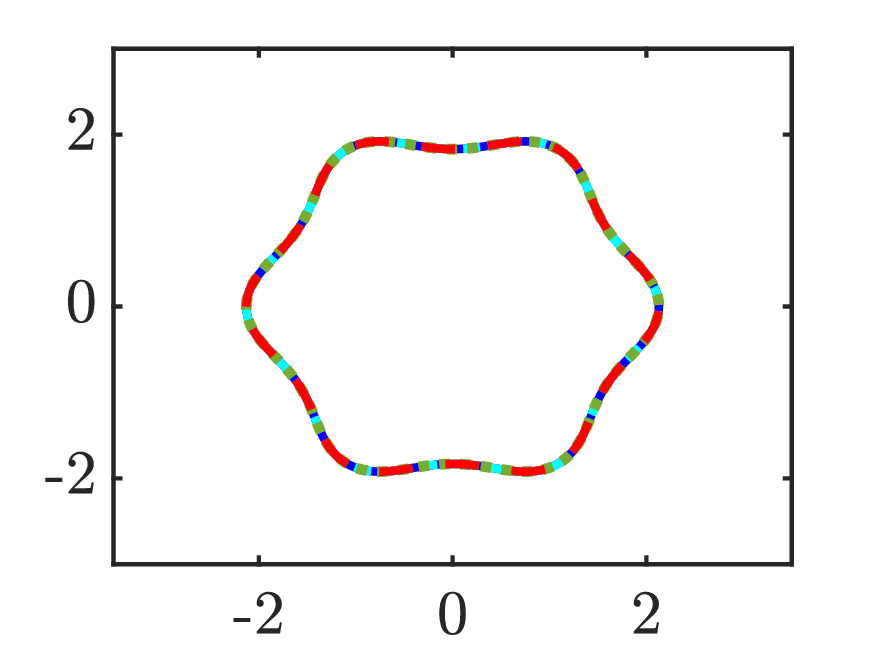}}
	\end{minipage}\\
	\begin{minipage}[t]{0.33\linewidth}
		\centering
		\subfloat[$t=1$]{\includegraphics[width=4cm,height=3cm]{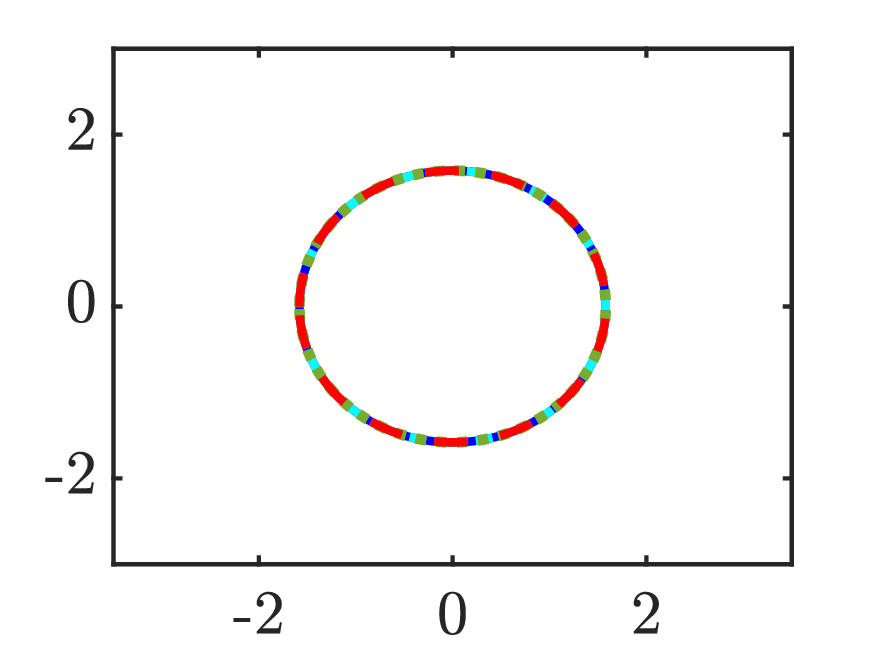}}
	\end{minipage}%
	\begin{minipage}[t]{0.33\linewidth}
		\centering
		\subfloat[$t=1.8$]{\includegraphics[width=4cm,height=3cm]{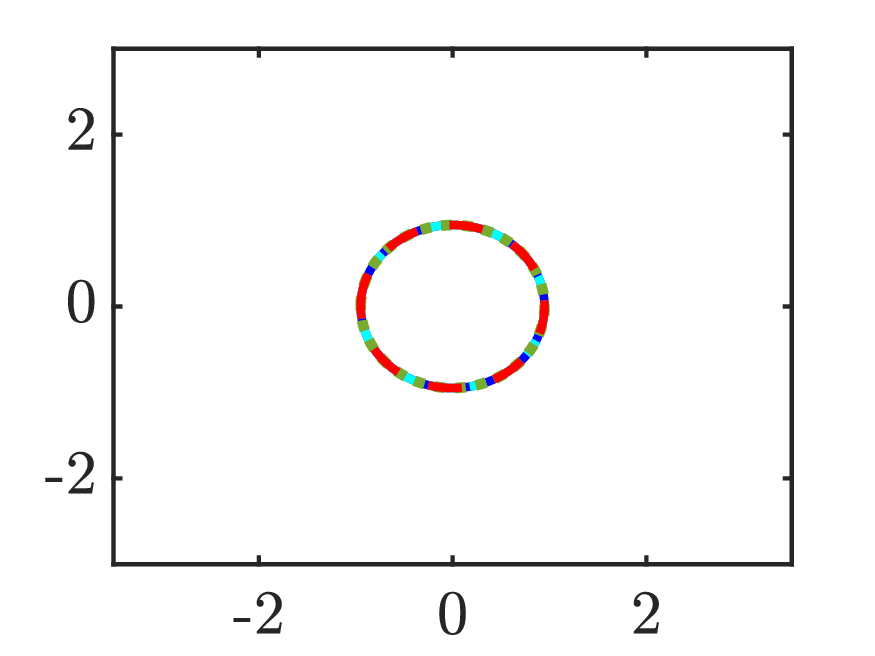}}
	\end{minipage}%
	\begin{minipage}[t]{0.33\linewidth}
		\centering
		\subfloat[$t=2.2$]{\includegraphics[width=4cm,height=3cm]{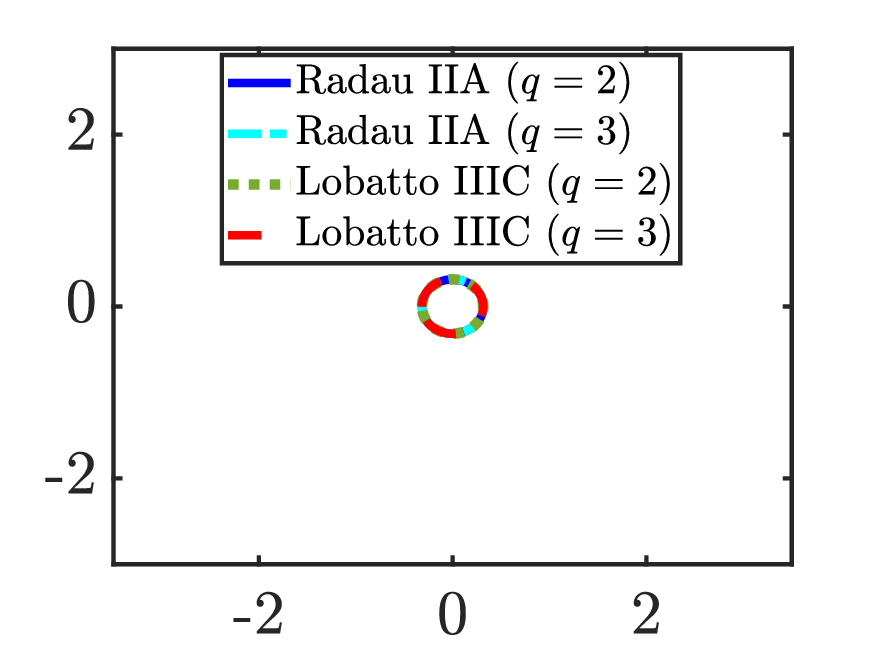}}
	\end{minipage}
	\vspace{-3mm}
	\caption{Evolution of the flower-shaped curve \eqref{Flower} governed by CSF, with $\tau=1/120$ and $N=512$.}
	\label{EFlower}
\end{figure}

\begin{figure}[!htbp]
	\centering
	\begin{minipage}[t]{0.33\linewidth}
		\centering
		\subfloat[Normalized perimeter]{\includegraphics[width=4.3cm,height=4cm]{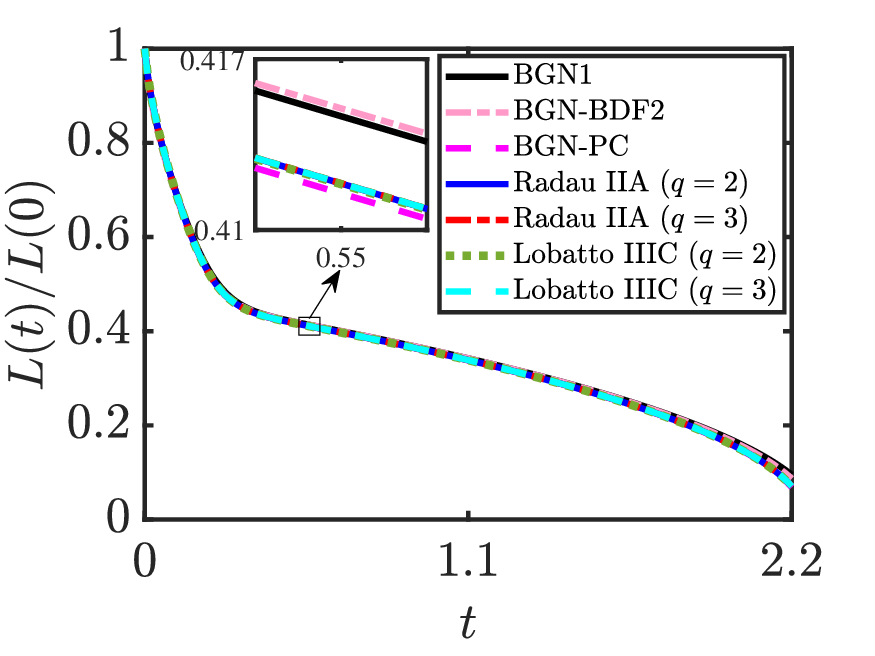}\label{figCSFFlowerL}}
	\end{minipage}%
	\begin{minipage}[t]{0.33\linewidth}
		\centering
		\subfloat[Relative area loss]{\includegraphics[width=4.3cm,height=4cm]{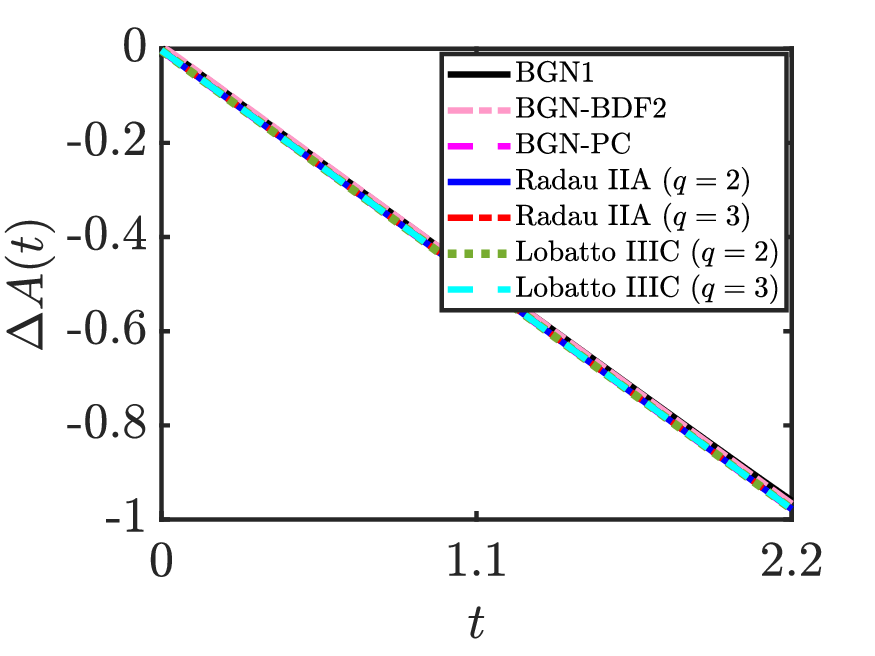}}
	\end{minipage}%
	\begin{minipage}[t]{0.33\linewidth}
		\centering
		\subfloat[Iteration count]{\includegraphics[width=4.3cm,height=4cm]{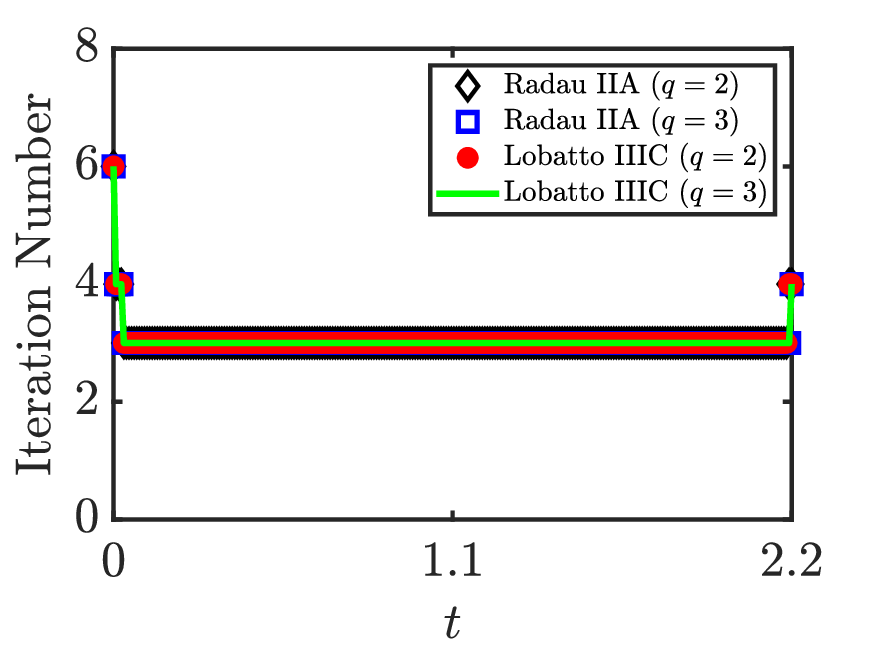}\label{figCSFFlowerI}}
	\end{minipage}\\
	\begin{minipage}[t]{0.5\linewidth}
		\centering
		\subfloat[Mesh ratio]{\includegraphics[width=6.4cm,height=4cm]{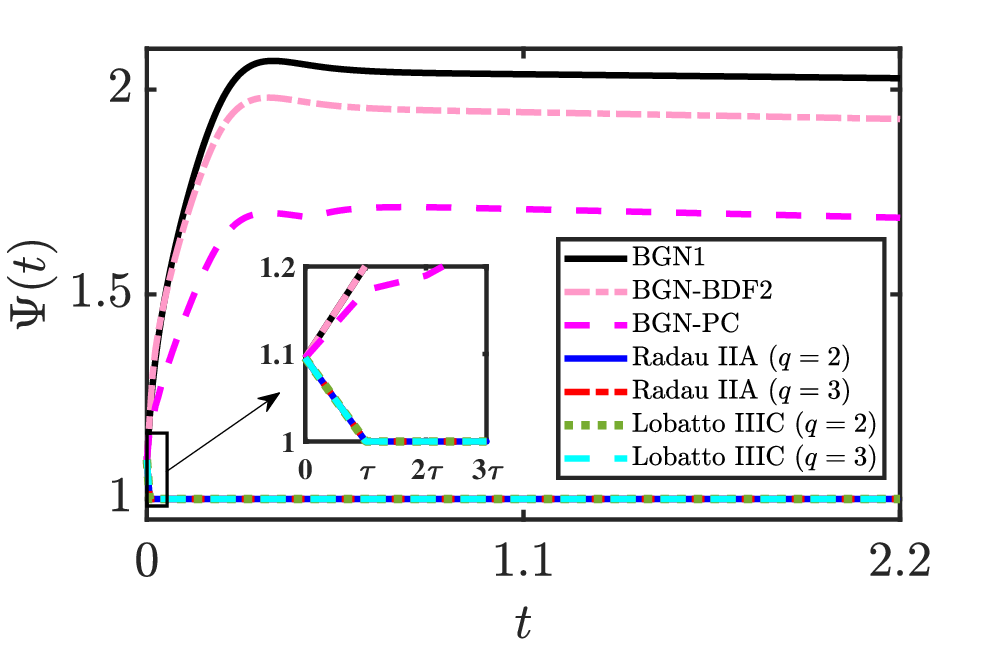}\label{figCSFFlowerR}}
	\end{minipage}%
	\begin{minipage}[t]{0.5\linewidth}
		\centering
		\subfloat[Mesh ratio deviation from 1]{\includegraphics[width=6.4cm,height=4cm]{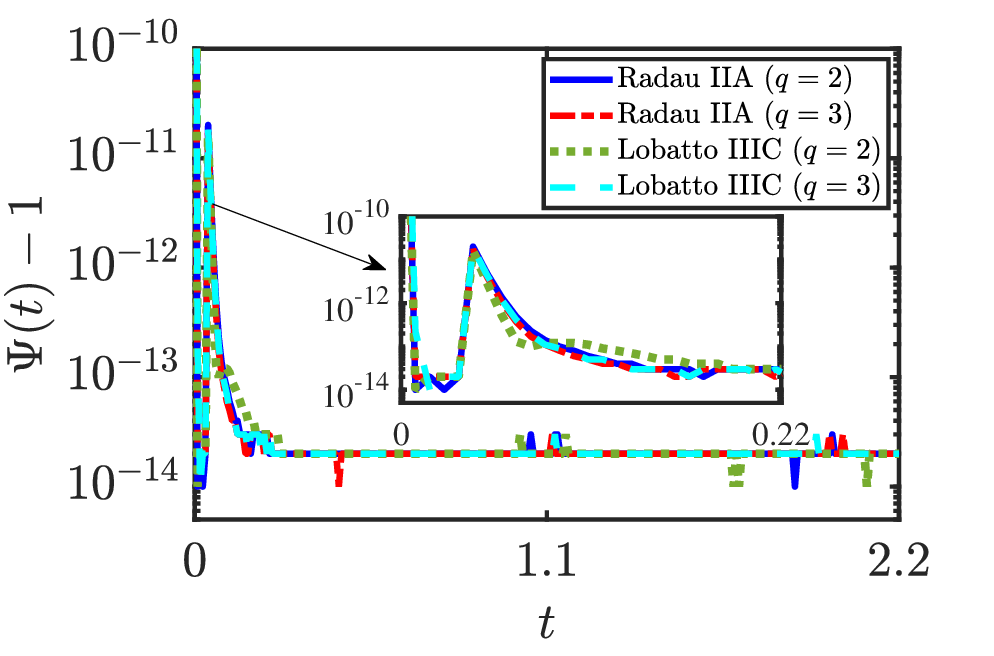}\label{figCSFFlowerR1}}
	\end{minipage}
	\vspace{-3mm}
	\caption{Evolution of the geometric quantities and iteration counts for initial data \eqref{Flower} governed by CSF, with $\tau=1/120$ and $N=512$.}
	\label{GEFlower}
\end{figure}

We first evolve a flower-shaped curve \cite{21SINUMBao},
\begin{equation}\label{Flower}
	\begin{cases}
		x(\rho)=[2+\cos(12\pi\rho)]\cos(2\pi\rho),\\
		y(\rho)=[2+\cos(12\pi\rho)]\sin(2\pi\rho),
	\end{cases}
	\quad \rho\in\mathbb{I}=[0,1],
\end{equation}
under CSF with $\tau=1/120$ and $N=512$. Figure \ref{EFlower} shows the six petals vanishing until a circle remains, which then shrinks; both RK families capture this. Figure \ref{GEFlower} collects the geometric diagnostics. All five schemes are energy stable (Figure~\ref{figCSFFlowerL}), but only the Radau IIA and Lobatto IIIC schemes keep the mesh exactly equidistributed from the very first step (Figure \ref{figCSFFlowerR1}), a property that does not depend on the initial mesh; the three classical BGN schemes cannot sustain it (Figure \ref{figCSFFlowerR}). Moreover, the iteration count settles to about 3 per step (Figure \ref{figCSFFlowerI}), confirming the efficiency of the solver of Section~\ref{Section5} despite the fully implicit, strongly nonlinear system.

\begin{figure}[!htbp]
	\centering
	\begin{minipage}[t]{0.33\linewidth}
		\centering
		\subfloat[Initial curve]{\includegraphics[width=4cm,height=3cm]{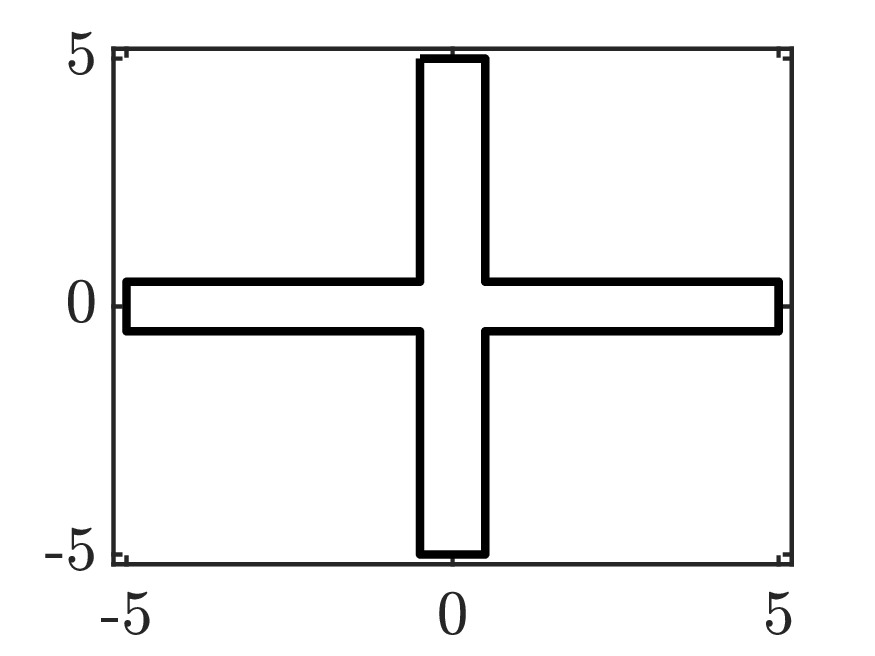}}
	\end{minipage}%
	\begin{minipage}[t]{0.33\linewidth}
		\centering
		\subfloat[$t=0.2$]{\includegraphics[width=4cm,height=3cm]{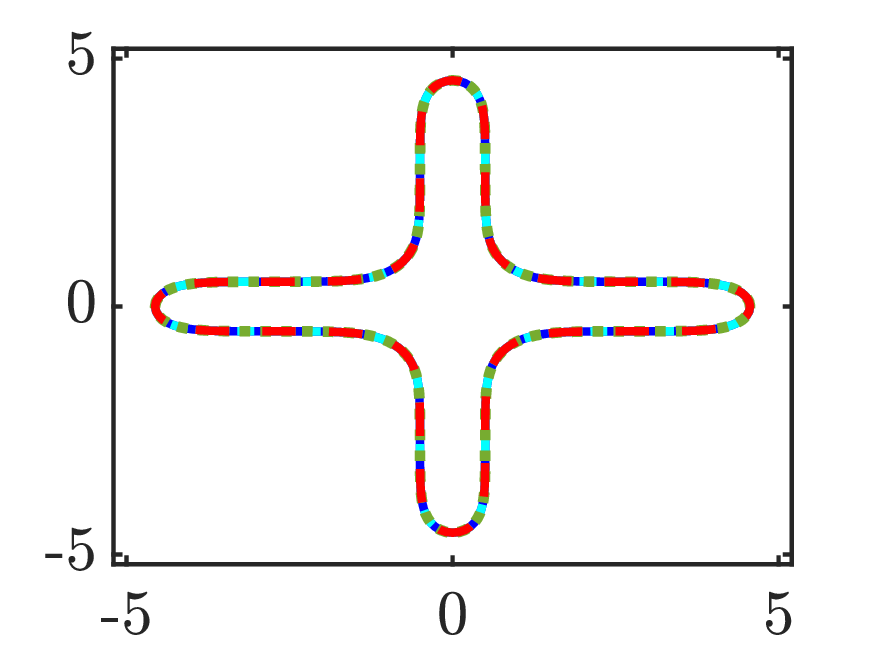}}
	\end{minipage}%
	\begin{minipage}[t]{0.33\linewidth}
		\centering
		\subfloat[$t=0.5$]{\includegraphics[width=4cm,height=3cm]{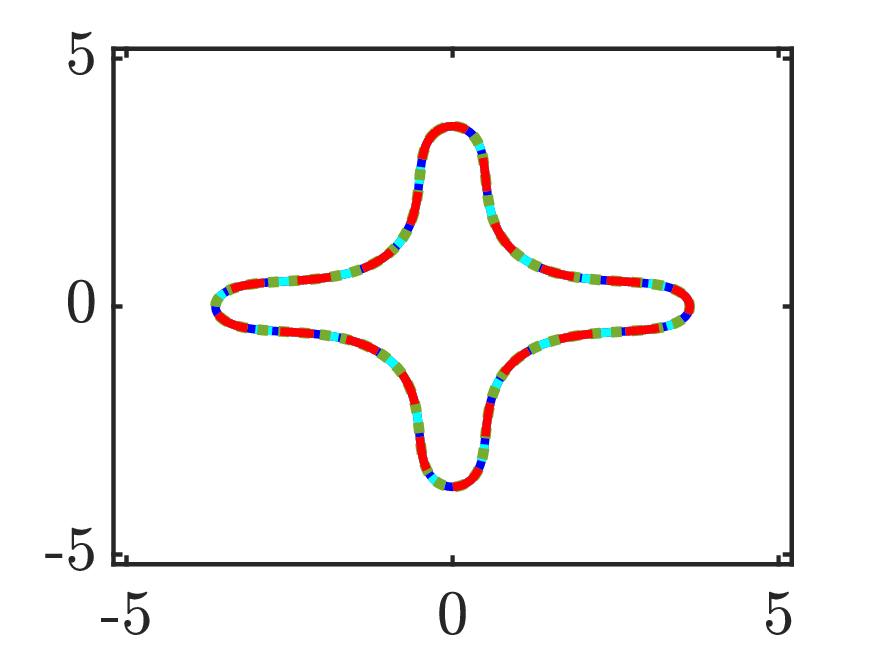}}
	\end{minipage}\\
	\begin{minipage}[t]{0.33\linewidth}
		\centering
		\subfloat[$t=0.8$]{\includegraphics[width=4cm,height=3cm]{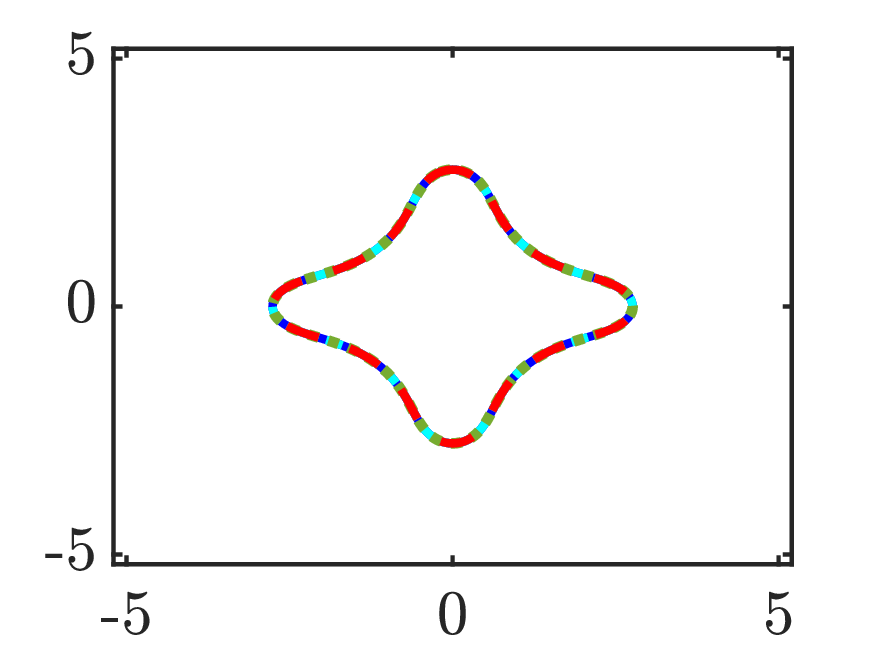}}
	\end{minipage}%
	\begin{minipage}[t]{0.33\linewidth}
		\centering
		\subfloat[$t=1.8$]{\includegraphics[width=4cm,height=3cm]{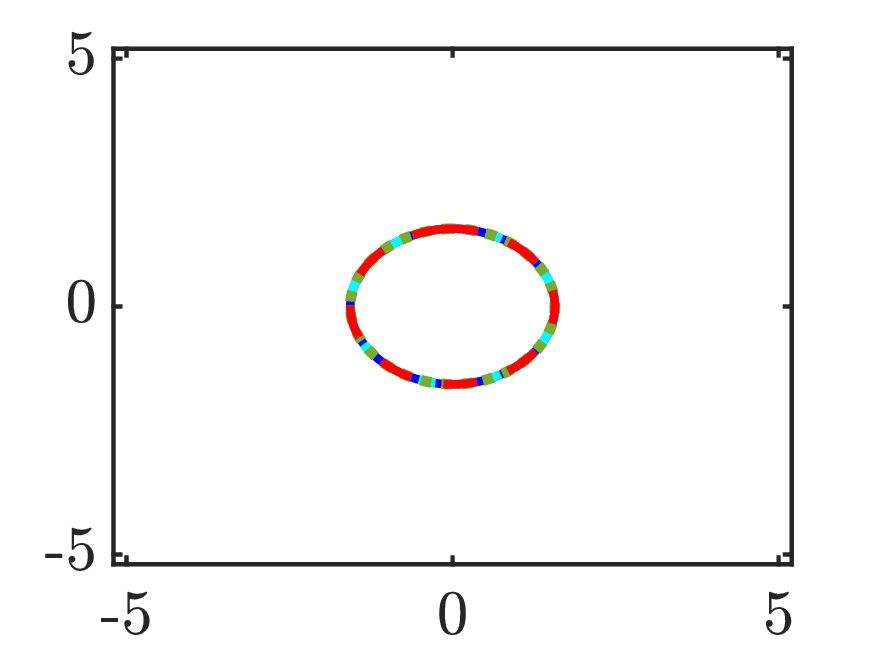}}
	\end{minipage}%
	\begin{minipage}[t]{0.33\linewidth}
		\centering
		\subfloat[$t=3$]{\includegraphics[width=4cm,height=3cm]{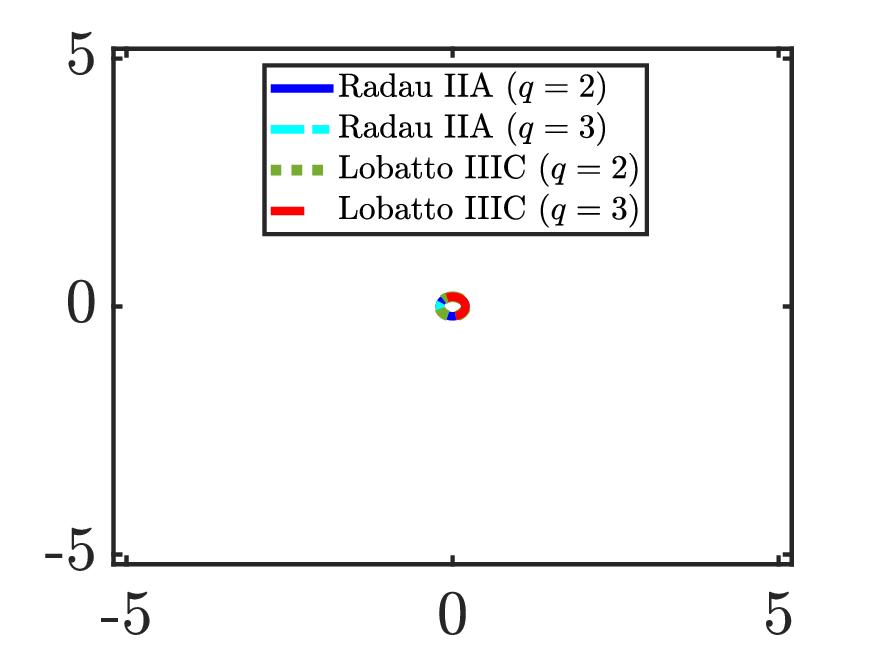}}
	\end{minipage}
	\vspace{-3mm}
	\caption{Evolution of the cross-shaped curve governed by CSF, with $\tau=1/160$ and $N=320$.}
	\label{EFCS}
\end{figure}

\begin{figure}[!htbp]
	\centering
	\begin{minipage}[t]{0.33\linewidth}
		\centering
		\subfloat[Normalized perimeter]{\includegraphics[width=4.3cm,height=4cm]{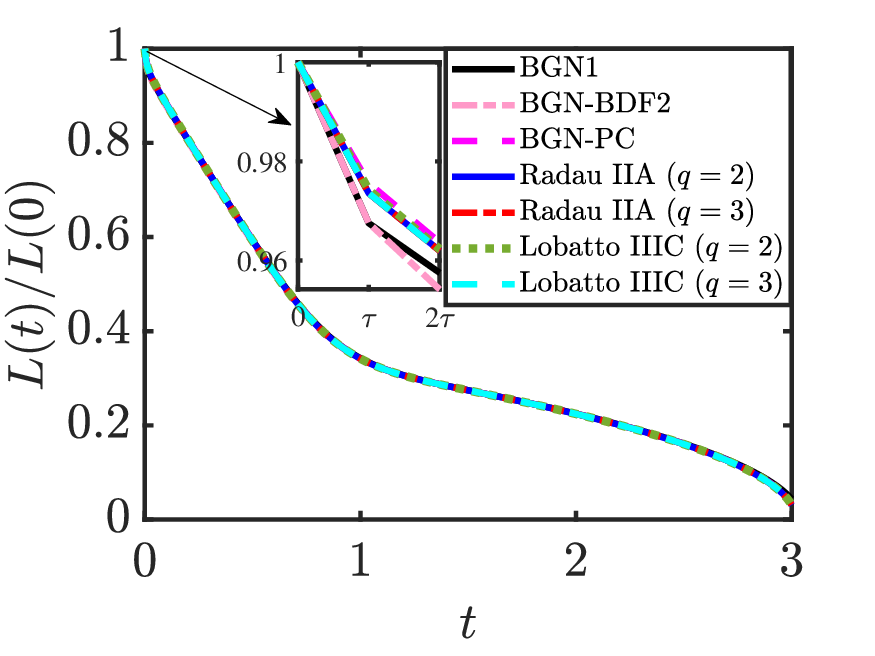}\label{FigCSa}}
	\end{minipage}%
	\begin{minipage}[t]{0.33\linewidth}
		\centering
		\subfloat[Relative area loss]{\includegraphics[width=4.3cm,height=4cm]{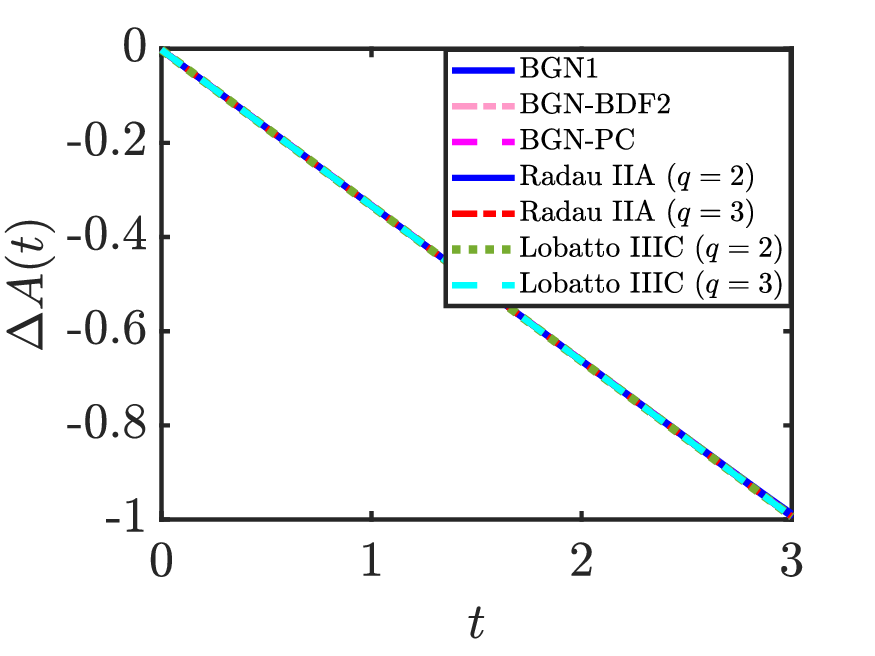}}
	\end{minipage}%
	\begin{minipage}[t]{0.33\linewidth}
		\centering
		\subfloat[Iteration count]{\includegraphics[width=4.3cm,height=4cm]{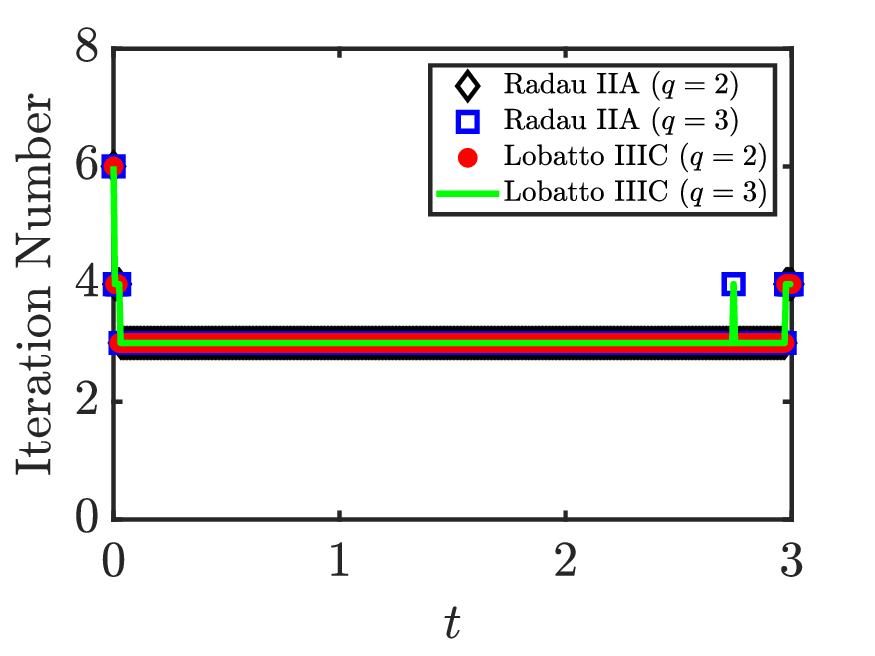}\label{FigCSc}}
	\end{minipage}\\
	\begin{minipage}[t]{0.5\linewidth}
		\centering
		\subfloat[Mesh ratio]{\includegraphics[width=6.4cm,height=4cm]{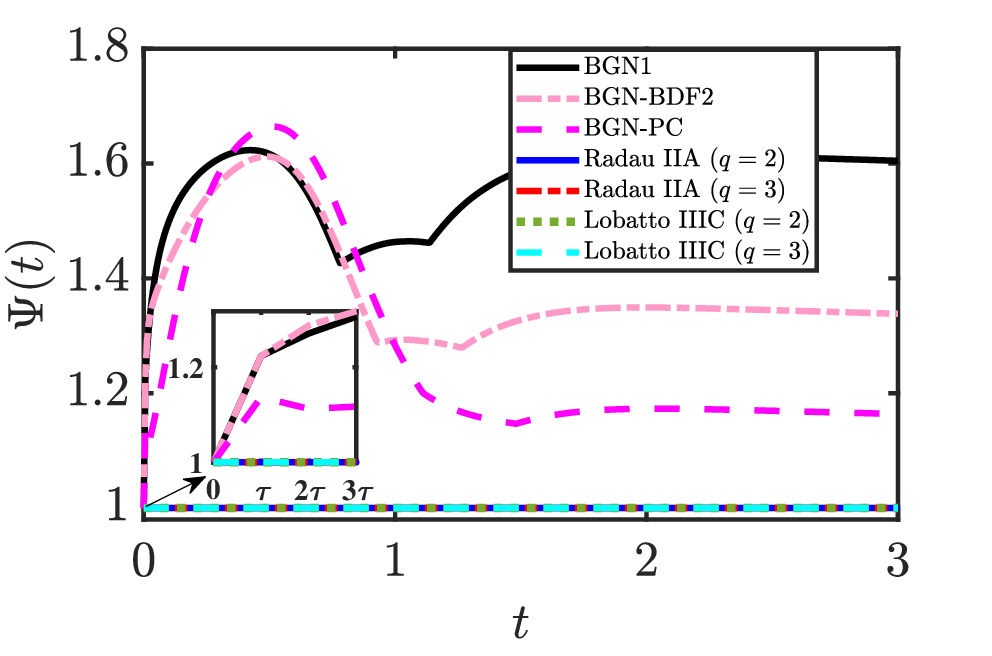}\label{FigCSd}}
	\end{minipage}%
	\begin{minipage}[t]{0.5\linewidth}
		\centering
		\subfloat[Mesh ratio deviation from 1]{\includegraphics[width=6.4cm,height=4cm]{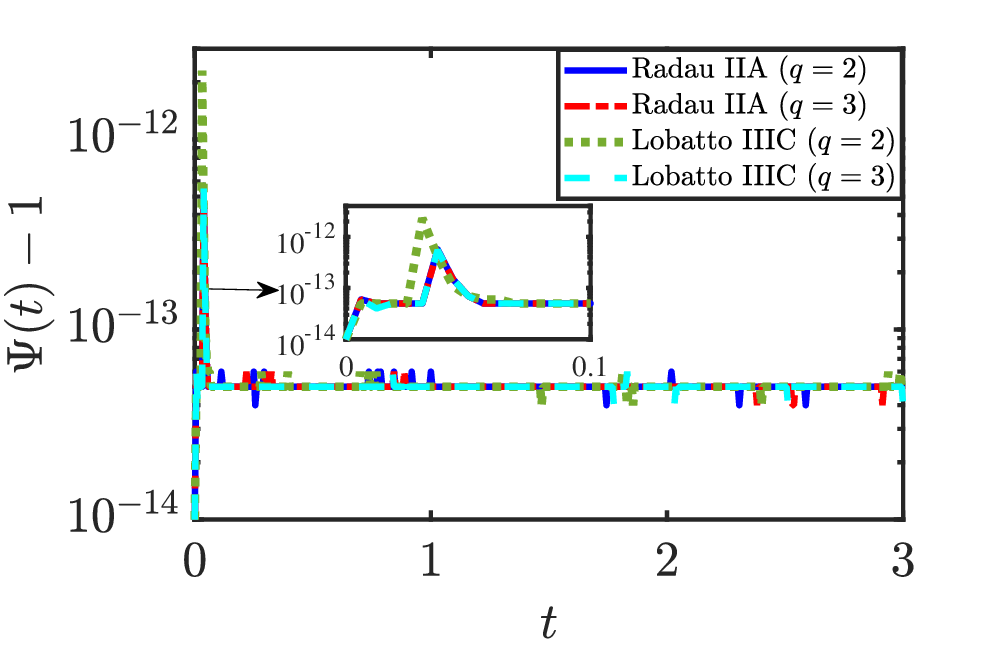}\label{FigCSe}}
	\end{minipage}
	\vspace{-3mm}
	\caption{Evolution of the geometric quantities and iteration counts for the cross-shaped curve governed by CSF, with $\tau=1/160$ and $N=320$.}
	\label{GECS}
\end{figure}

Next we take a cross-shaped curve, built from two perpendicular rectangles with aspect ratio $10{:}1$, and evolve it under CSF with $\tau=1/160$, $N=320$. Figure \ref{EFCS} shows the corners rounding off into a shrinking circle, reproduced by both RK families. The diagnostics in Figure \ref{GECS} confirm a decreasing perimeter for all five schemes (Figure \ref{FigCSa}); the Radau IIA and Lobatto IIIC schemes additionally keep the mesh exactly uniform (Figure \ref{FigCSe}) at a low iteration cost (Figure \ref{FigCSc}), whereas BGN1, BGN-BDF2 and BGN-PC fail to do so (Figure \ref{FigCSd}).

\begin{table}[!htbp]
	\caption{Manifold errors and observed convergence orders of the Radau IIA ($q=2,3$) methods for SDF at $T=0.5$, using initial data \eqref{eq6.2} and the parameter relations $\tau=0.05h^{2/3}$ and $\tau=0.05h^{2/5}$ for $q=2$ and $q=3$, respectively.}
	\label{tableSDFRad}
	\centering
	\renewcommand{\arraystretch}{1.4}
	\begin{tabular}{|c|c|cccc|}
		\hline
		\multirow{3}{*}{Radau IIA ($q=2$)} & $\tau$
		& $1/80$ & $1/160$ & $1/320$ & $1/640$ \\ \cline{2-6}
		& $\mathcal{E}_{\mathcal{M}}$
		& 6.05E-1 & 7.24E-2 & 1.05E-2 & 1.31E-3 \\
		\cline{2-6}
		& Order
		& -- & 3.06 & 2.79 & 3.00 \\ \hline
	\end{tabular}
	\\[1mm]
	\begin{tabular}{|c|c|cccc|}
		\hline
		\multirow{3}{*}{Radau IIA ($q=3$)} & $\tau$
		& $1/40$ & $1/80$ & $1/160$ & $1/320$ \\ \cline{2-6}
		& $\mathcal{E}_{\mathcal{M}}$
		& 1.10E-0 & 4.62E-2 & 1.45E-3 & 4.51E-5 \\
		\cline{2-6}
		& Order
		& -- & 4.57 & 4.99 & 5.00 \\ \hline
	\end{tabular}
\end{table}
\begin{table}[!htbp]
	\caption{Manifold errors and observed convergence orders of the Lobatto IIIC ($q=2,3$) methods for SDF at $T=0.5$, using initial data \eqref{eq6.2} and the parameter relations $\tau=0.05h$ and $\tau=0.05h^{1/2}$ for $q=2$ and $q=3$, respectively.}
	\label{tableSDFLob}
	\centering
	\renewcommand{\arraystretch}{1.4}
	\begin{tabular}{|c|c|cccc|}
		\hline
		\multirow{3}{*}{Lobatto IIIC ($q=2$)} & $\tau$
		& $1/400$ & $1/800$ & $1/1600$ & $1/3200$ \\ \cline{2-6}
		& $\mathcal{E}_{\mathcal{M}}$
		& 9.02E-2 & 2.29E-2 & 5.75E-3 & 1.44E-3 \\
		\cline{2-6}
		& Order
		& -- & 1.98 & 1.99 & 2.00 \\ \hline
	\end{tabular}
	\\[1mm]
	\begin{tabular}{|c|c|cccc|}
		\hline
		\multirow{3}{*}{Lobatto IIIC ($q=3$)} & $\tau$
		& $1/80$ & $1/160$ & $1/320$ & $1/640$ \\ \cline{2-6}
		& $\mathcal{E}_{\mathcal{M}}$
		& 1.75E-1 & 1.12E-2 & 7.02E-4 & 4.37E-5 \\
		\cline{2-6}
		& Order
		& -- & 3.97 & 4.00 & 4.00 \\ \hline
	\end{tabular}
\end{table}

\subsection{Surface diffusion flow}\label{subsec6.2}
We turn to evolution under SDF. Convergence is again checked on the ellipse \eqref{eq6.2}, with results in Tables \ref{tableSDFRad}--\ref{tableSDFLob}; they confirm the theoretical orders $2q-1$ for Radau IIA and $2q-2$ for Lobatto IIIC \cite{1996Hairer}, $q=2,3$.

\begin{figure}[!htbp]
	\centering
	\begin{minipage}[t]{0.33\linewidth}
		\centering
		\subfloat[Initial curve]{\includegraphics[width=4cm,height=3cm]{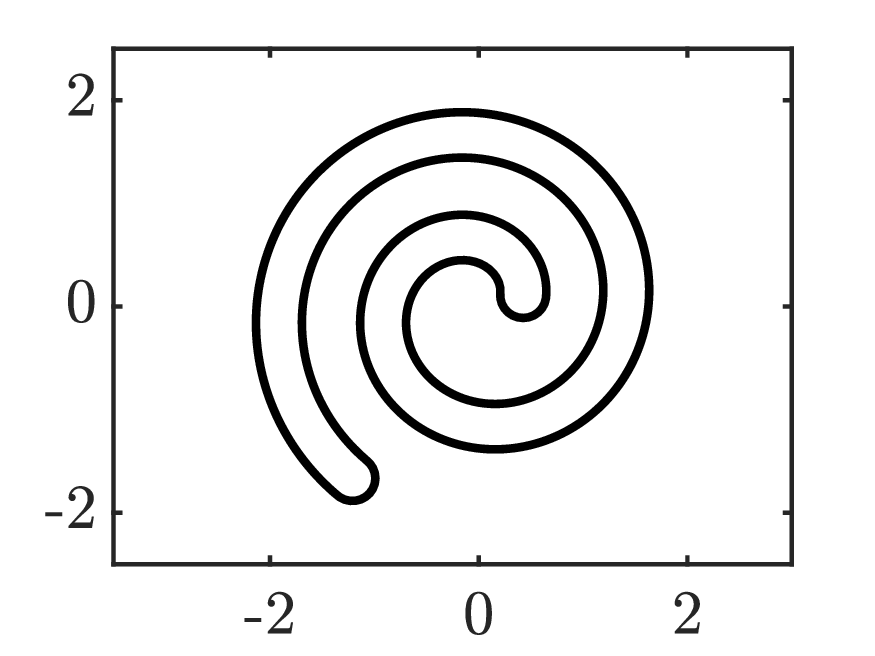}}
	\end{minipage}%
	\begin{minipage}[t]{0.33\linewidth}
		\centering
		\subfloat[$t=0.05$]{\includegraphics[width=4cm,height=3cm]{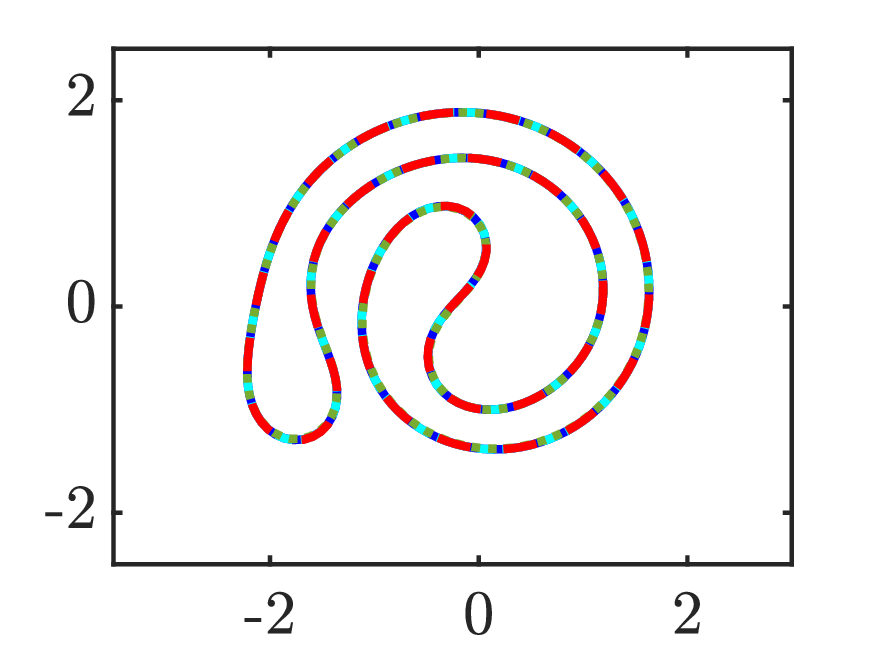}}
	\end{minipage}%
	\begin{minipage}[t]{0.33\linewidth}
		\centering
		\subfloat[$t=0.2$]{\includegraphics[width=4cm,height=3cm]{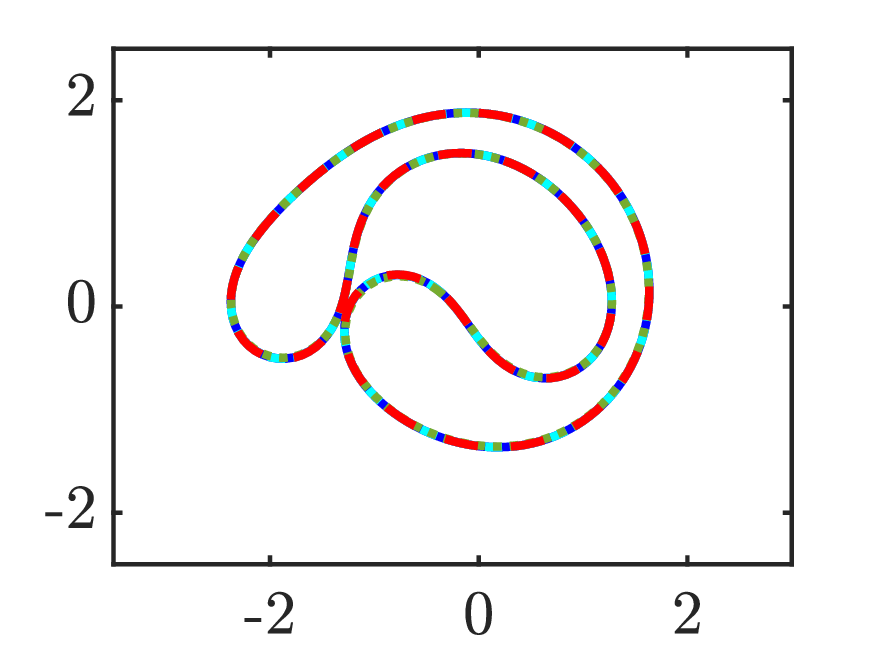}}
	\end{minipage}\\
	\begin{minipage}[t]{0.33\linewidth}
		\centering
		\subfloat[$t=0.5$]{\includegraphics[width=4cm,height=3cm]{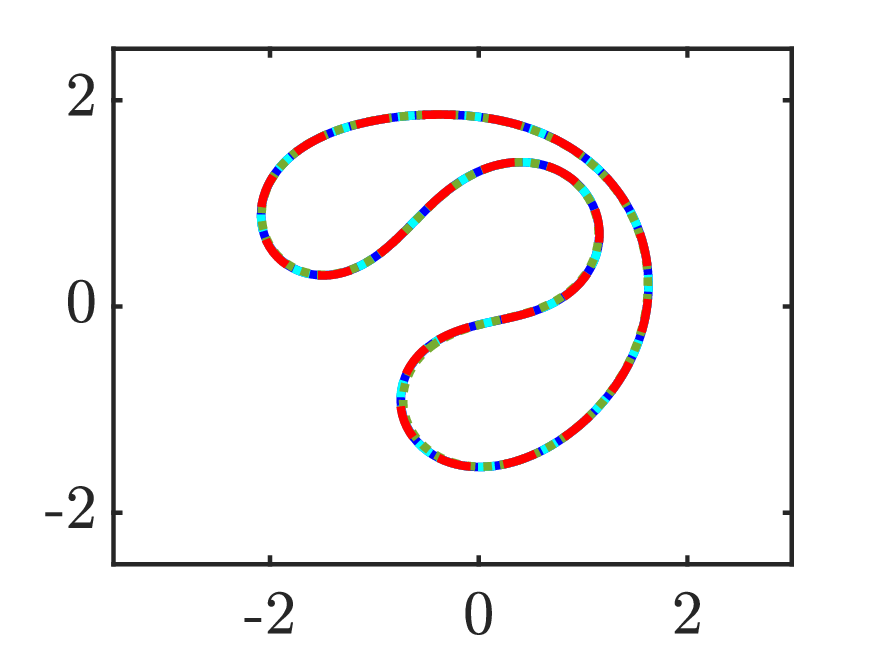}}
	\end{minipage}%
	\begin{minipage}[t]{0.33\linewidth}
		\centering
		\subfloat[$t=0.9$]{\includegraphics[width=4cm,height=3cm]{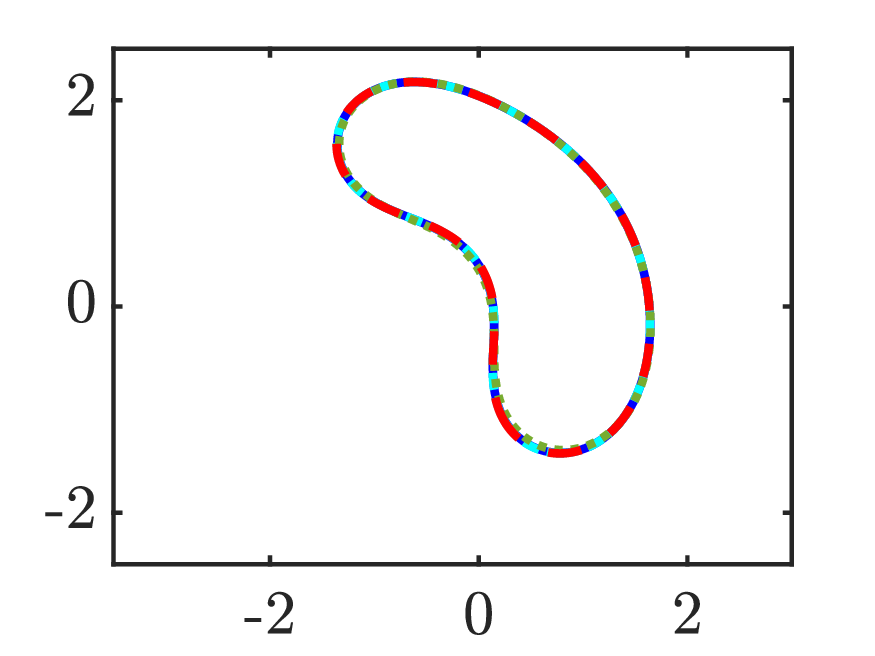}}
	\end{minipage}%
	\begin{minipage}[t]{0.33\linewidth}
		\centering
		\subfloat[$t=3$]{\includegraphics[width=4cm,height=3cm]{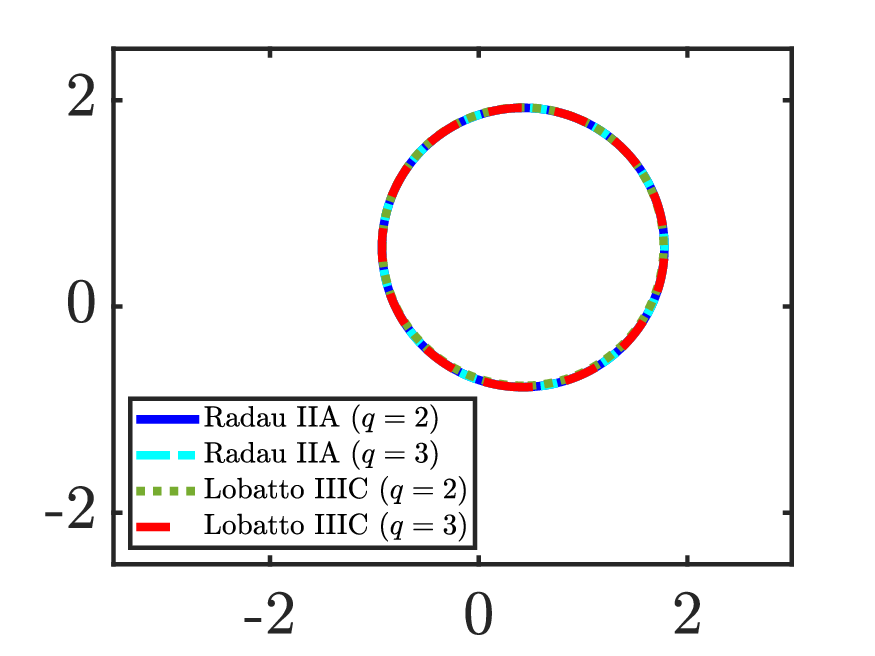}}
	\end{minipage}
	\vspace{-3mm}
	\caption{Evolution of the double-spiral curve \eqref{spiral} governed by SDF, with $\tau=1/1000$ and $N=256$.}
	\label{EFSDFZC}
\end{figure}

\begin{figure}[!htbp]
	\centering
	\begin{minipage}[t]{0.33\linewidth}
		\centering
		\subfloat[Normalized perimeter]{\includegraphics[width=4.3cm,height=4cm]{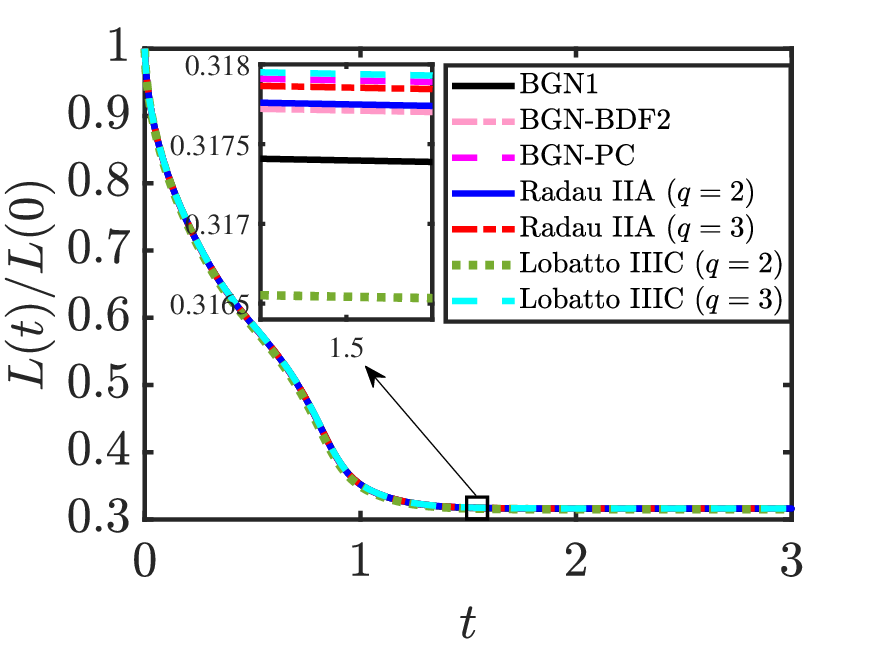}\label{figDSa}}
	\end{minipage}%
	\begin{minipage}[t]{0.33\linewidth}
		\centering
		\subfloat[Relative area loss]{\includegraphics[width=4.3cm,height=4cm]{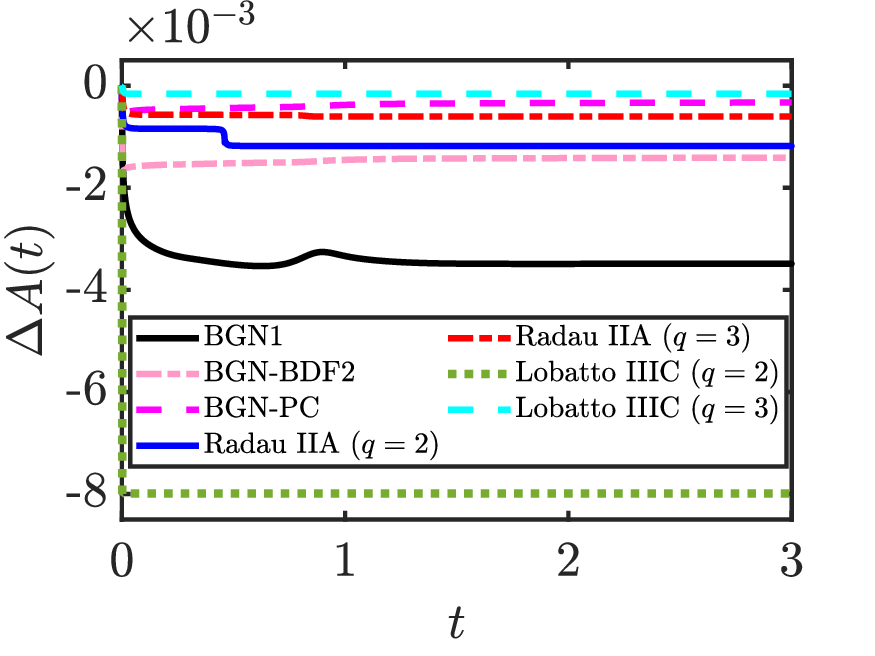}}
	\end{minipage}%
	\begin{minipage}[t]{0.33\linewidth}
		\centering
		\subfloat[Iteration count]{\includegraphics[width=4.3cm,height=4cm]{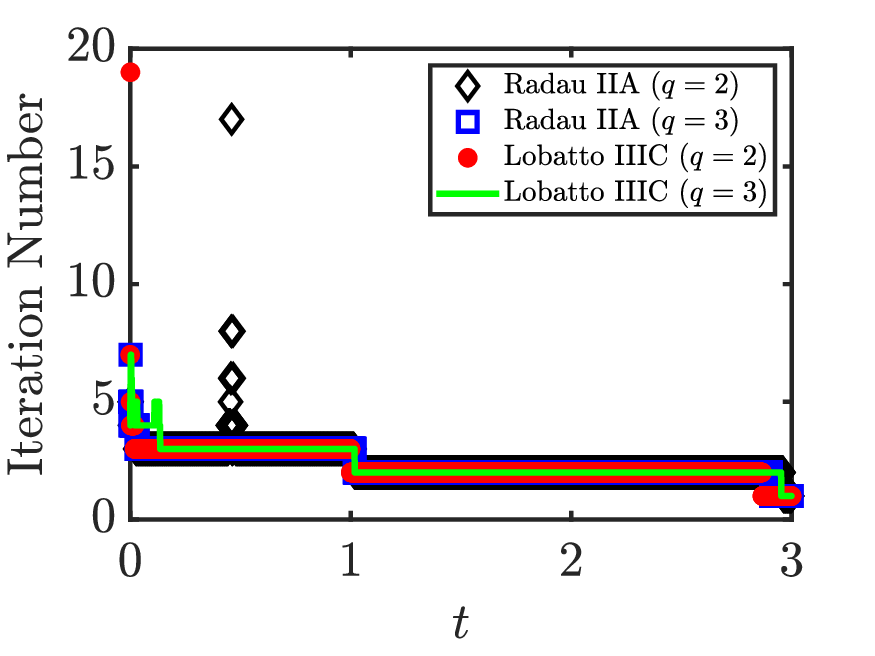}\label{figDSc}}
	\end{minipage}\\
	\begin{minipage}[t]{0.5\linewidth}
		\centering
		\subfloat[Mesh ratio]{\includegraphics[width=6.4cm,height=4cm]{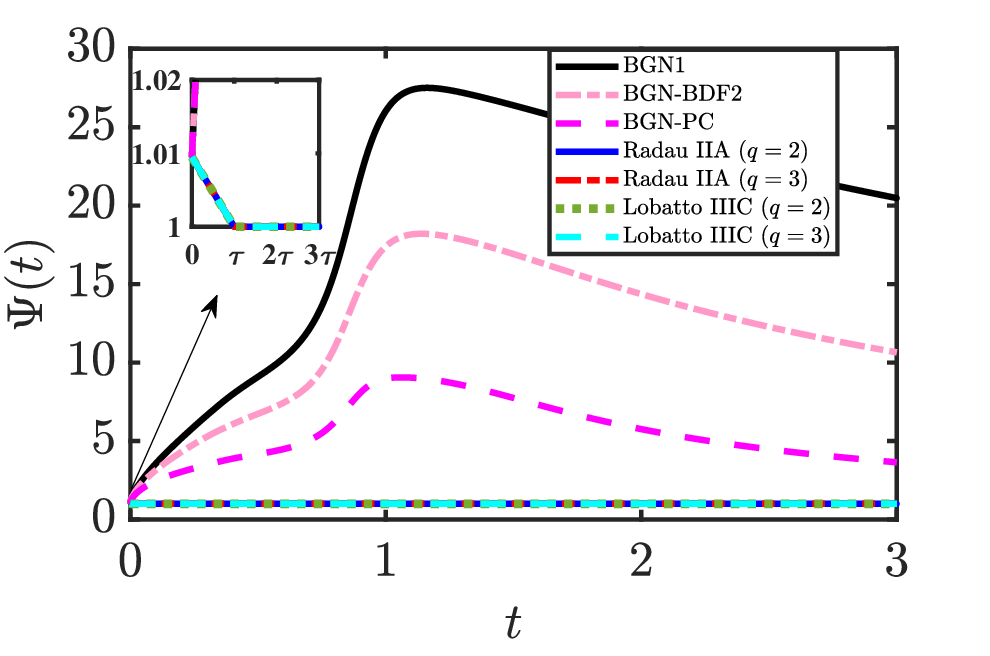}\label{figDSd}}
	\end{minipage}%
	\begin{minipage}[t]{0.5\linewidth}
		\centering
		\subfloat[Mesh ratio deviation from 1]{\includegraphics[width=6.4cm,height=4cm]{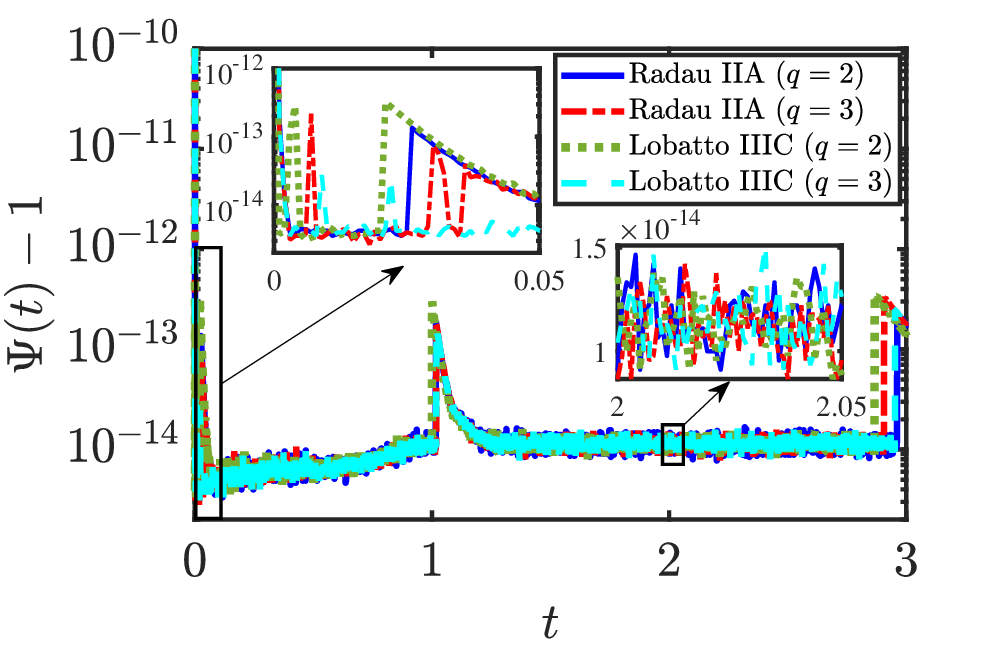}\label{figDSe}}
	\end{minipage}
	\vspace{-3mm}
	\caption{Evolution of the geometric quantities and iteration counts for the initial data \eqref{spiral} governed by SDF, with $\tau=1/1000$ and $N=256$.}
	\label{GESDFZC}
\end{figure}

\begin{figure}[!htbp]
	\centering
	\begin{minipage}[t]{0.33\linewidth}
		\centering
		\subfloat[Initial curve]{\includegraphics[width=4cm,height=3cm]{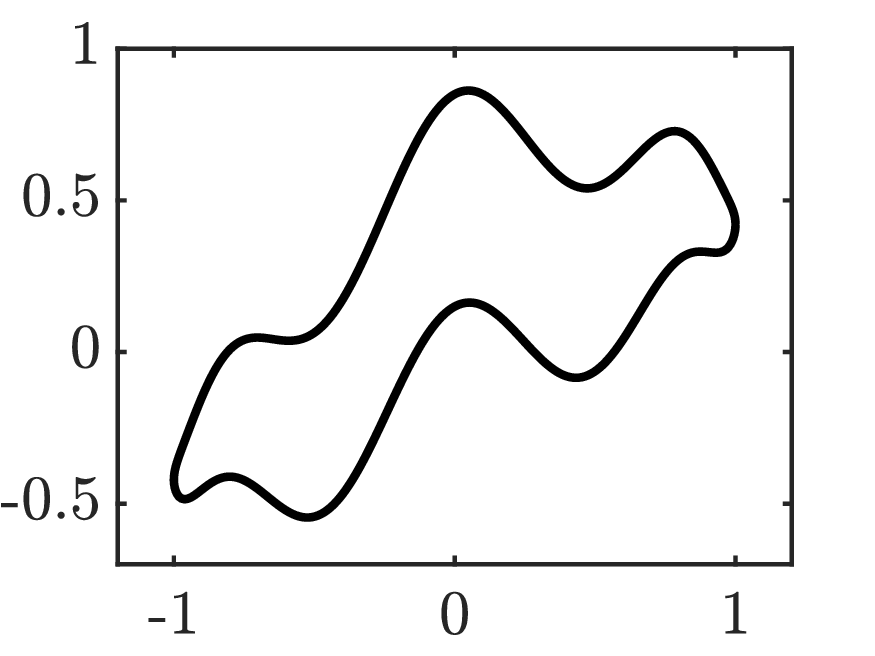}}
	\end{minipage}%
	\begin{minipage}[t]{0.33\linewidth}
		\centering
		\subfloat[$t=0.001$]{\includegraphics[width=4cm,height=3cm]{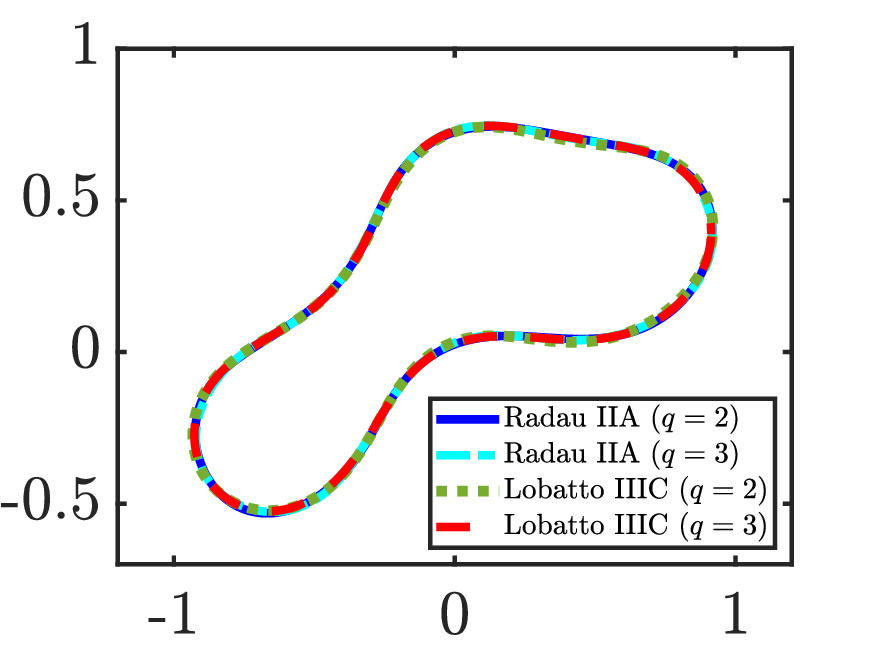}}
	\end{minipage}%
	\begin{minipage}[t]{0.33\linewidth}
		\centering
		\subfloat[$t=0.005$]{\includegraphics[width=4cm,height=3cm]{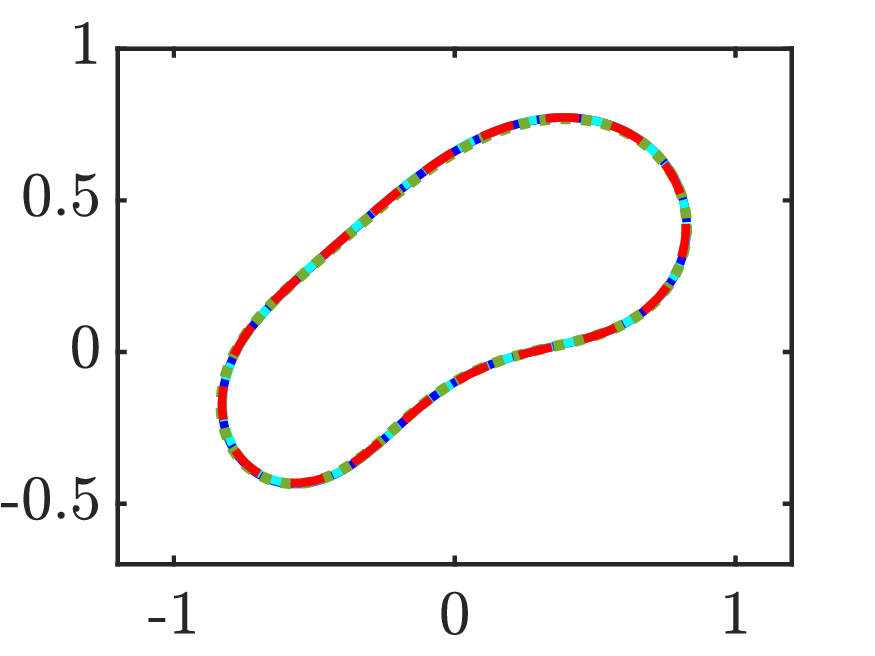}}
	\end{minipage}\\
	\begin{minipage}[t]{0.33\linewidth}
		\centering
		\subfloat[$t=0.01$]{\includegraphics[width=4cm,height=3cm]{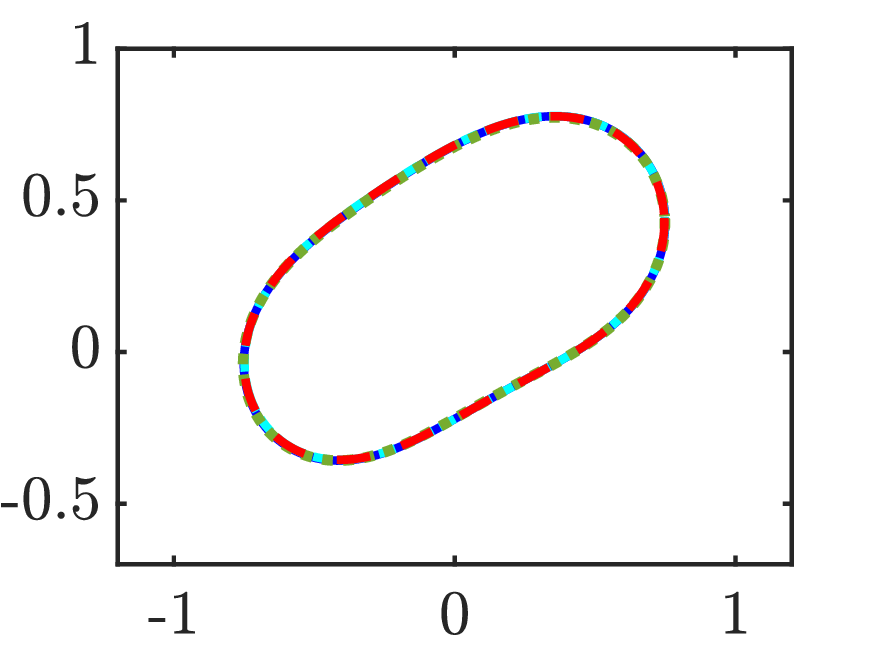}}
	\end{minipage}%
	\begin{minipage}[t]{0.33\linewidth}
		\centering
		\subfloat[$t=0.02$]{\includegraphics[width=4cm,height=3cm]{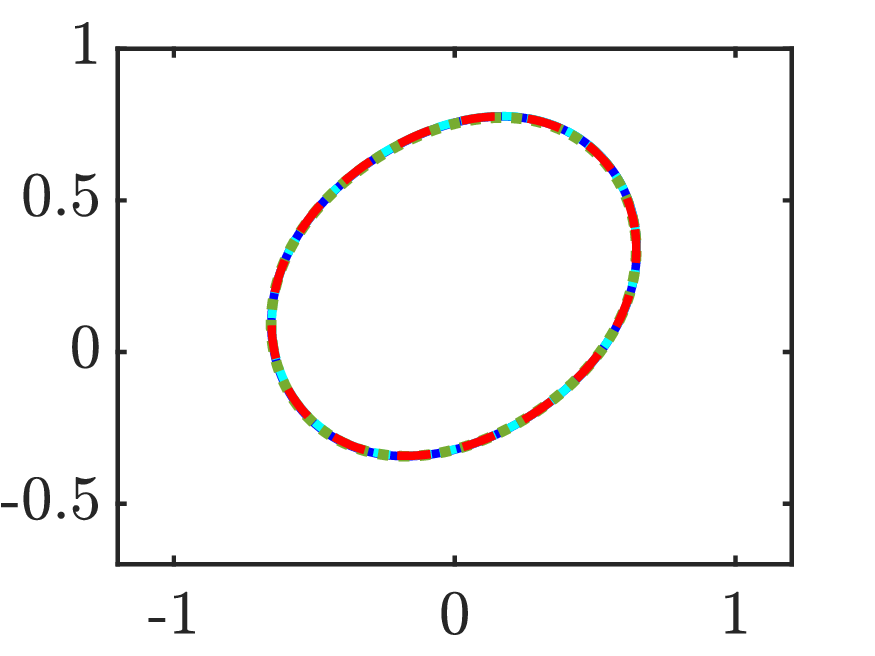}}
	\end{minipage}%
	\begin{minipage}[t]{0.33\linewidth}
		\centering
		\subfloat[$t=0.1$]{\includegraphics[width=4cm,height=3cm]{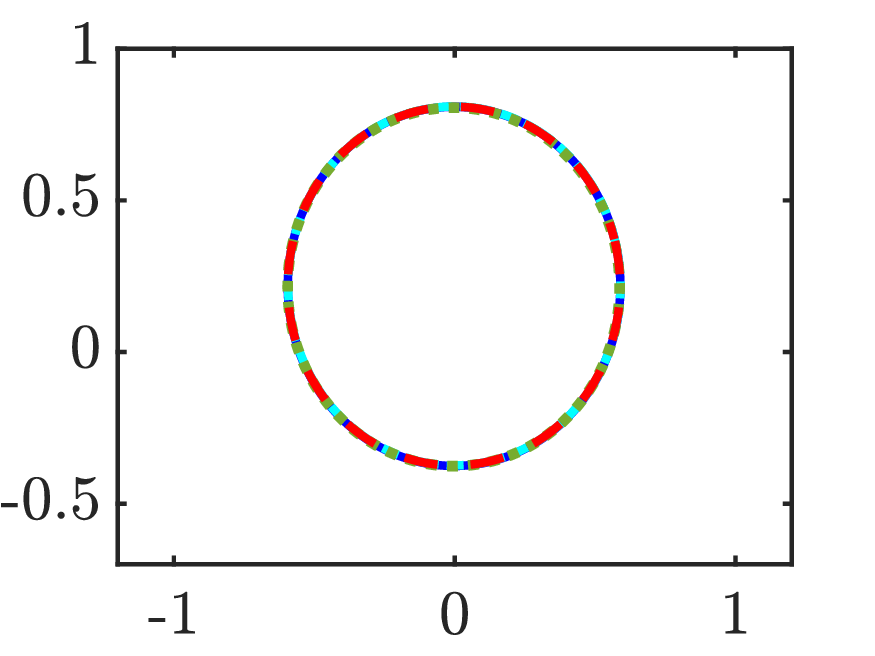}}
	\end{minipage}
	\vspace{-3mm}
	\caption{Evolution of the Mikula-\v{S}ev\v{c}ovi\v{c} curve \eqref{Ms} governed by SDF, with $\tau=1/1000$ and $N=512$.}
	\label{EFMS}
\end{figure}
\begin{figure}[!htbp]
	\centering
	\begin{minipage}[t]{0.5\linewidth}
		\centering
		\subfloat[Normalized perimeter]{\includegraphics[width=6.4cm,height=4cm]{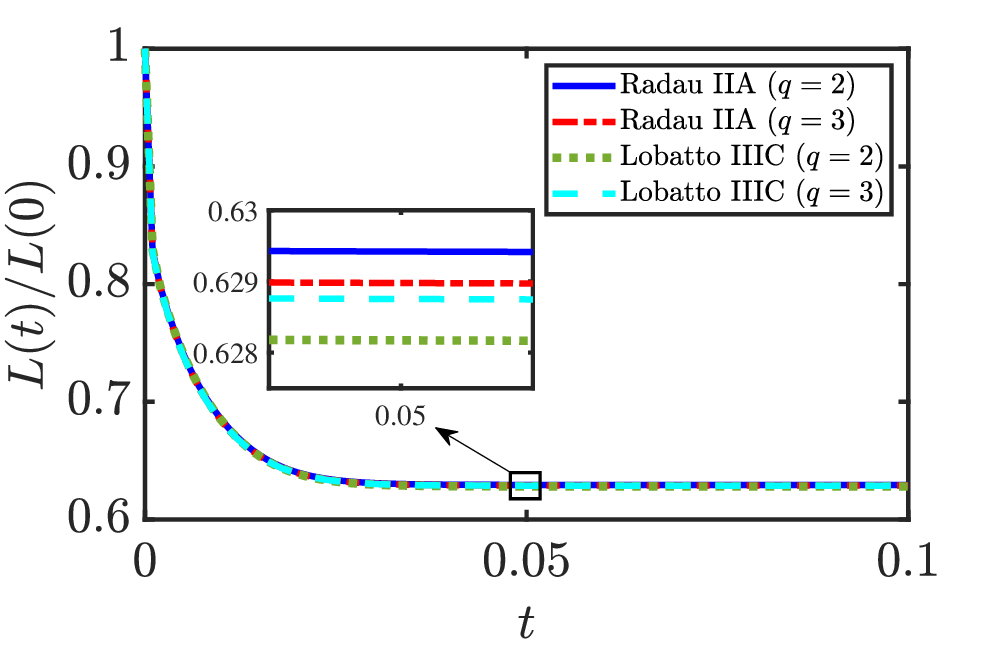}}
	\end{minipage}%
	\begin{minipage}[t]{0.5\linewidth}
		\centering
		\subfloat[Relative area loss]{\includegraphics[width=6.4cm,height=4cm]{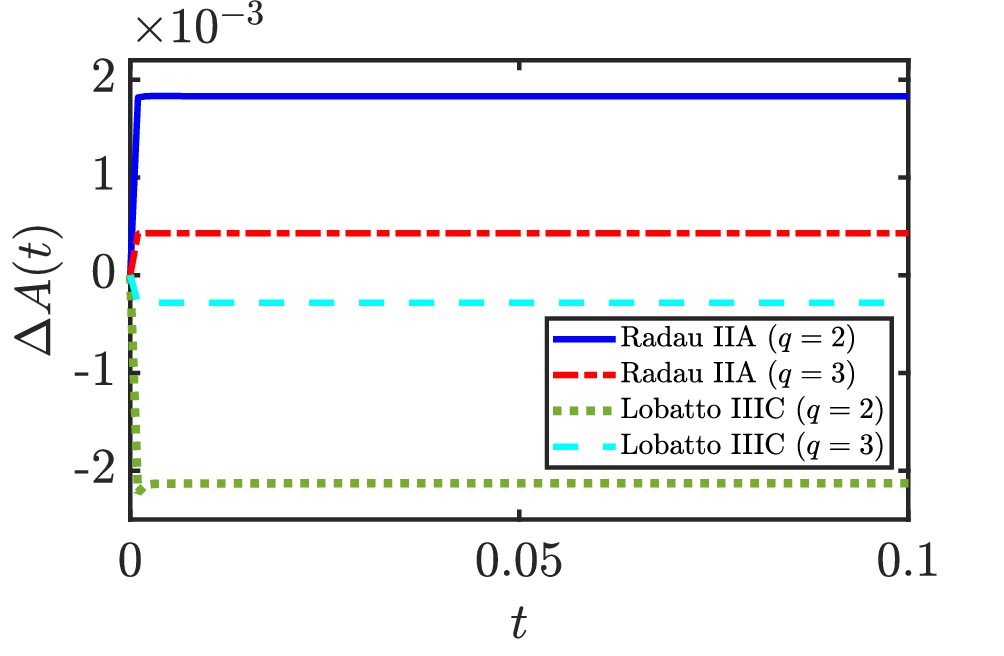}}
	\end{minipage}\\
	\begin{minipage}[t]{0.5\linewidth}
		\centering
		\subfloat[Iteration count]{\includegraphics[width=6.4cm,height=4cm]{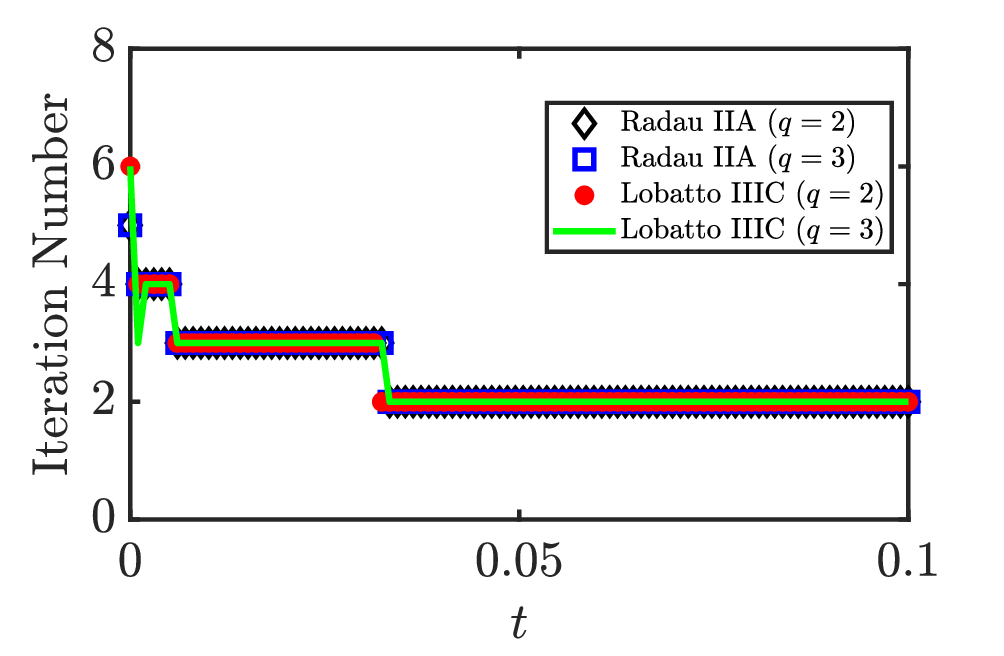}}
	\end{minipage}%
	\begin{minipage}[t]{0.5\linewidth}
		\centering
		\subfloat[Mesh ratio details]{\includegraphics[width=6.4cm,height=4cm]{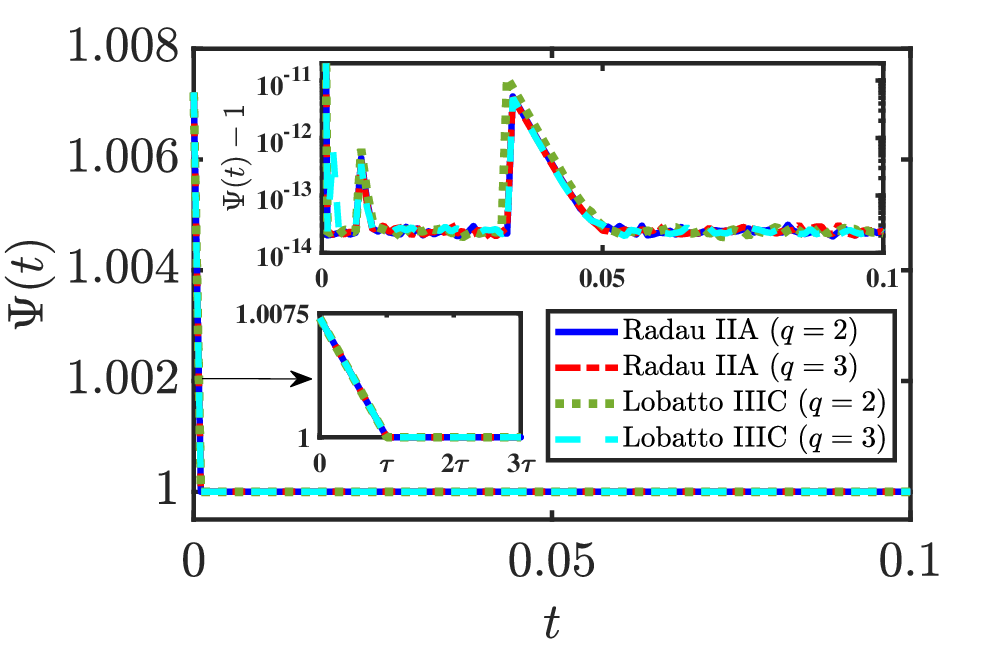}}
	\end{minipage}
	\vspace{-3mm}
	\caption{Evolution of the geometric quantities and iteration counts for the initial data \eqref{Ms} governed by SDF, with $\tau=1/1000$ and $N=512$.}
	\label{GEMS}
\end{figure}

A harder example is the closed double-spiral, given piecewise by
\begin{subequations}\label{spiral}
	\begin{align}
		&\left\{
		\begin{aligned}
			x(\rho) &= (0.4+0.16\alpha(\rho))\cos\alpha(\rho)
			-0.22T_2(\alpha(\rho)),\\
			y(\rho) &= (0.4+0.16\alpha(\rho))\sin\alpha(\rho)
			+0.22T_1(\alpha(\rho)),
		\end{aligned}
		\right.
		&\quad 0\leq\rho<\frac{1}{4},
		\\[1mm]
		&\left\{
		\begin{aligned}
			x(\rho) &= (0.4+0.528\pi)\cos(3.3\pi)
			-0.22\cos\eta_1(\rho)T_2(3.3\pi)\\
			&\quad +0.22\sin\eta_1(\rho)T_1(3.3\pi),\\
			y(\rho) &= (0.4+0.528\pi)\sin(3.3\pi)
			+0.22\cos\eta_1(\rho)T_1(3.3\pi)\\
			&\quad +0.22\sin\eta_1(\rho)T_2(3.3\pi),
		\end{aligned}
		\right.
		&\quad \frac{1}{4}\leq\rho<\frac{1}{2},
		\\[1mm]
		&\left\{
		\begin{aligned}
			x(\rho) &= (0.4+0.16\beta(\rho))\cos\beta(\rho)
			+0.22T_2(\beta(\rho)),\\
			y(\rho) &= (0.4+0.16\beta(\rho))\sin\beta(\rho)
			-0.22T_1(\beta(\rho)),
		\end{aligned}
		\right.
		&\quad \frac{1}{2}\leq\rho<\frac{3}{4},
		\\[1mm]
		&\left\{
		\begin{aligned}
			x(\rho) &= 0.44\cos(0.25)
			+0.22\cos\eta_2(\rho)T_2(0.25)\\
			&\quad -0.22\sin\eta_2(\rho)T_1(0.25),\\
			y(\rho) &= 0.44\sin(0.25)
			-0.22\cos\eta_2(\rho)T_1(0.25)\\
			&\quad -0.22\sin\eta_2(\rho)T_2(0.25),
		\end{aligned}
		\right.
		&\quad \frac{3}{4}\leq\rho\leq1,
	\end{align}
\end{subequations}
with
\begin{equation}\nonumber
	\begin{aligned}
		&\eta_1(\rho)= \pi(4\rho-1),
		&&\eta_2(\rho)= \pi(4\rho-3),\\
		&\alpha(\rho)= 0.25+(13.2\pi-1)\rho,
		&&\beta(\rho)= 3.3\pi-(13.2\pi-1)
		\left(\rho-\frac{1}{2}\right),\\
		&T_1(t)= \frac{0.16\cos t-(0.4+0.16t)\sin t}
		{\sqrt{0.16^2+(0.4+0.16t)^2}},
		&&T_2(t)= \frac{0.16\sin t+(0.4+0.16t)\cos t}
		{\sqrt{0.16^2+(0.4+0.16t)^2}}.
	\end{aligned}
\end{equation}
One readily checks that \eqref{spiral} is piecewise smooth, continuous at the break points, and closed, $\mathbf{X}(1)=\mathbf{X}(0)$.

Figure \ref{EFSDFZC} ($\tau=1/1000$, $N=256$) shows both ends of the spiral smoothing and unwinding into a circular steady state, captured by all four RK runs. In Figure \ref{GESDFZC} the Radau IIA and Lobatto IIIC schemes again display perimeter decay (Figure \ref{figDSa}), exact equidistribution (Figure \ref{figDSe}) and very few iterations (Figure \ref{figDSc}), even for this intricate shape; the BGN-type schemes instead develop large mesh ratios (Figure \ref{figDSd}) and eventually break down.

A non-convex Mikula-\v{S}ev\v{c}ovi\v{c} curve \cite{2001MS} provides a further test:
\begin{equation}\label{Ms}
	\begin{cases}
		x=\cos(2\pi\rho),\qquad \rho\in\mathbb{I}=[0,1],\\
		y=\tfrac{1}{2}\bigl( \sin(\cos(2\pi\rho))+\sin(2\pi\rho)[0.7+\sin(2\pi\rho)\sin^2(6\pi\rho)]\bigr).
	\end{cases}
\end{equation}
Under SDF (Figure \ref{EFMS}) the protrusions smooth out and the curve settles to a circle, resolved accurately by both RK families. The diagnostics in Figure \ref{GEMS} confirm perimeter decay, exact equidistribution and low iteration counts, as before.

\begin{figure}[!htbp]
	\centering
	\begin{minipage}[t]{0.5\linewidth}
		\centering
		\subfloat[Flower-shaped curve evolving under SDF]{\includegraphics[width=6.4cm,height=4cm]{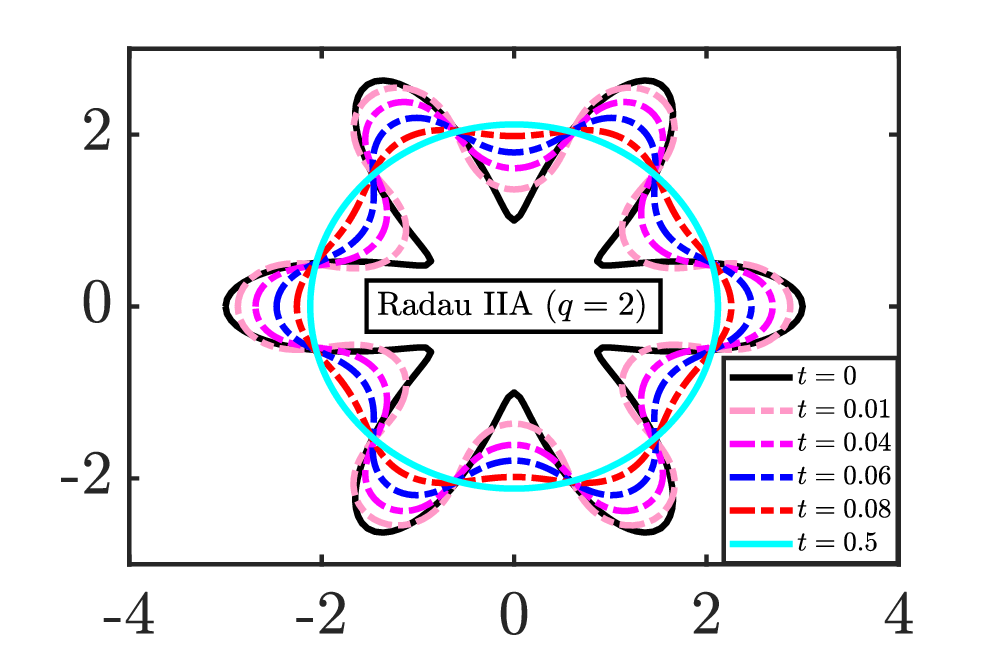}}
	\end{minipage}%
	\begin{minipage}[t]{0.5\linewidth}
		\centering
		\subfloat[Cross-shaped curve evolving under SDF]{\includegraphics[width=6.4cm,height=4cm]{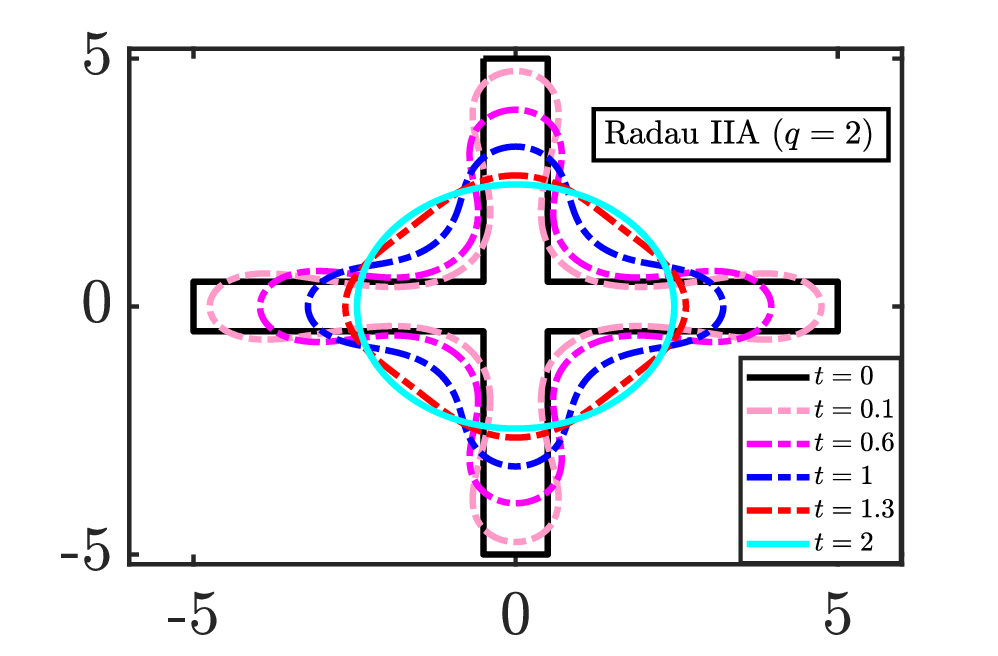}}
	\end{minipage}
	\vspace{-3mm}
	\caption{Evolution of the flower-shaped curve \eqref{Flower} and the cross-shaped curve governed by SDF, using the Radau IIA method ($q=2$) with $\tau=1/200$ and $N=320$.}
	\label{FlowerCS}
\end{figure}

Finally, we apply the SDF to the flower-shaped \eqref{Flower} and cross-shaped curves, with the results presented in Figure~\ref{FlowerCS}. Unlike the CSF-driven evolutions shown in Figures~\ref{EFlower} and \ref{EFCS}, these two curves do not evolve into continuously shrinking circles; instead, they converge to circular equilibria with conserved areas.

\section{Conclusions}\label{Section7}
We have developed a class of high-order, mesh-equidistributing and energy-stable Runge--Kutta (RK) methods for geometric flows of curves. The schemes apply algebraically stable RK methods to the temporal discretisation of the parametric finite element approximation built on the classical BGN formulation, and rest on an equivalent fully discrete formulation that preserves mesh equidistribution. From this formulation, energy stability follows directly from the algebraic stability of the RK coefficients; no additional flow maps or  auxiliary variables are needed to ensure both properties. Using the algebraically stable Radau IIA and Lobatto IIIC families, we obtain schemes of order two through five, and solve the resulting fully implicit, strongly nonlinear systems efficiently by a damped Newton iteration. The numerical experiments confirm exact mesh equidistribution, energy stability, and high-order temporal convergence rates. Extending the framework to three-dimensional surfaces is nontrivial: unlike the planar case, exact mesh equidistribution can no longer be guaranteed in general, since the tangential velocity on a surface is underdetermined by the geometric condition alone and thus admits no unique equidistributing choice. In future work, we aim to incorporate relaxation-parameter techniques to improve mesh quality for evolving surfaces.

\appendix
\appendixnotitle \label{appendixA}
The Butcher tableaux of the two‑ to three‑stage Radau IIA and Lobatto IIIC methods  are listed below \cite{1996Hairer}:
\begin{itemize}
		\item The 2‑stage, second‑order Lobatto IIIC method:
	\begin{equation}\label{eqLob2}
		\begin{array}{c|c}
			\mathbf c & \mathbf A\\ \hline
			& \mathbf b^T
		\end{array}
		=
		\begin{array}{c|cc}
			0 &\frac12 & -\frac12 \\[2mm]
			1 & \frac12 & \phantom{-}\frac12 \\ \hline
			& \frac12 & \phantom{-}\frac12
		\end{array}
	\end{equation}
	
		\item The 3‑stage, fourth‑order Lobatto IIIC method:
	\begin{equation}\label{eqLob3}
		\begin{array}{c|c}
			\mathbf c & \mathbf A\\ \hline
			& \mathbf b^T
		\end{array}
		=
		\begin{array}{c|ccc}
			0 & \frac16 & -\frac13 & \phantom{-}\frac16\\[2mm]
			\frac12 & \frac16 &\phantom{-} \frac5{12} & -\frac1{12}\\[2mm]
			1 & \frac16 & \phantom{-} \frac23 & \phantom{-}\frac16\\ \hline
			& \frac16 & \phantom{-}\frac23 & \phantom{-}\frac16
		\end{array}.
	\end{equation}
	
	\item The 2‑stage, third‑order Radau IIA method:
	\begin{equation}\label{eqRad2}
		\begin{array}{c|c}
			\mathbf c & \mathbf A\\ \hline
			& \mathbf b^T
		\end{array}
		=
		\begin{array}{c|cc}
			\frac{1}{3} & \frac{5}{12} & -\frac{1}{12}\\[2mm]
			1 & \frac{3}{4} & \phantom{-}\frac{1}{4}\\ \hline
			& \frac{3}{4} & \phantom{-}\frac{1}{4}
		\end{array}.
	\end{equation}
	
	\item The 3‑stage, fifth‑order Radau IIA method:
	\begin{equation}\label{eqRad3}
		\begin{array}{c|c}
			\mathbf c & \mathbf A\\ \hline
			& \mathbf b^T
		\end{array}
		=
		\begin{array}{c|ccc}
			\frac{4-\sqrt6}{10}
			& \frac{88-7\sqrt6}{360}
			& \frac{296-169\sqrt6}{1800}
			& \frac{3\sqrt6-2}{225}\\[2mm]
			\frac{4+\sqrt6}{10}
			& \frac{296+169\sqrt6}{1800}
			& \frac{88+7\sqrt6}{360}
			& \frac{-2-3\sqrt6}{225}\\[2mm]
			1
			& \frac{16-\sqrt6}{36}
			& \frac{16+\sqrt6}{36}
			& \frac19 \\ \hline
			& \frac{16-\sqrt6}{36}
			& \frac{16+\sqrt6}{36}
			& \frac19
		\end{array}.
	\end{equation}

\end{itemize}
It is readily verified that all the aforementioned RK methods are algebraically stable and satisfy the stiff accuracy condition $a_{qi}=b_i$ for $i=1,\ldots,q$, where $q=2,3$.

\bibliographystyle{siamplain}
\bibliography{references}

@Article{2019SISCAkrivis,
  title =	 {Energy-decaying extrapolated {RK-SAV} methods for the {A}llen-{C}ahn and {C}ahn-{H}illiard equations},
  author =	 {G. Akrivis and B. Li and D. Li},
   journal =	 {SIAM J. Sci. Comput.},
   volume =	 41,
   year =	 2019,
   pages =	 {A3703-A3727},
}

@Article{2024NMBao,
  title =	 {A structure-preserving parametric finite element method for geometric flows with anisotropic surface energy},
  author =	 {W. Bao and Y. Li},
   journal =	 {Numer. Math.},
   volume =	 156,
   year =	 2024,
   pages =	 {609-639},
}

@Article{2025MCBao,
  title =	 {A unified structure-preserving parametric finite element method for anisotropic surface diffusion},
  author =	 {W. Bao and Y. Li},
   journal =	 {Math. Comp.},
   volume =	 94,
   year =	 2025,
   pages =	 {2113-2149},
}

@Article{21SINUMBao,
  title =	 {A structure-preserving parametric finite element method for surface diffusion},
  author =	 {W. Bao and Q. Zhao},
   journal =	 {SIAM J. Numer. Anal.},
   volume =	 59,
   year =	 2021,
   pages =	 {2775-2799},
}

@Article{2017JCPBao,
  title =	 {A parametric finite element method for solid-state dewetting problems with anisotropic surface energies},
  author =	 {W. Bao and W. Jiang and Y. Wang and Q. Zhao},
   journal =	 {J. Comput. Phys.},
   volume =	 330,
   year =	 2017,
   pages =	 {380-400},
}

@Article{23NMPDEBao,
  title =	 {A structure-preserving finite element approximation of surface diffusion for curve networks and surface clusters},
  author =	 {W. Bao and H. Garcke and R. N\"{u}rnberg and Q. Zhao},
   journal =	 {Numer. Methods Partial Differential Equations},
   volume =	 39,
   year =	 2023,
   pages =	 {759-794},
}

@Article{26BaoarXiv,
  title =	 {Arbitrarily High-Order Structure-Preserving Parametric Finite Element Methods for Geometric {PDE}s via Local Pullback Flow Maps},
  author =	 {W. Bao and Y. Li and D. Wang},
     year =	 2026,
   note= {arXiv:2610.04389}
}

@Article{2007SISCBGN,
  title =	 {On the variational approximation of combined second and fourth order geometric evolution equations},
  author =	 {J. W. Barrett and H. Garcke and R. N\"{u}rnberg},
   journal =	 {SIAM J. Sci. Comput.},
   volume =	 29,
   year =	 2007,
   pages =	 {1006-1041},
}

@Article{2007JCPBGN,
  title =	 {A parametric finite element method for fourth order geometric evolution equations},
  author =	 {J. W. Barrett and H. Garcke and R. N\"{u}rnberg},
   journal =	 {J. Comput. Phys.},
   volume =	 222,
   year =	 2007,
   pages =	 {441-467},
}

@Article{2011BGN,
  title =	 {The approximation of planar curve evolutions by stable fully  implicit finite element schemes that equidistribute},
  author =	 {J. W. Barrett and H. Garcke and R. N\"{u}rnberg},
   journal =	 {Numer. Methods Partial Differential Equations},
   volume =	 27,
   year =	 2011,
   pages =	 {1-30},
}

@InCollection{2020HNABGN,
  title =	 {Parametric finite element approximations of curvature-driven interface evolutions},
  author =	 {J. W. Barrett and H. Garcke and R. N\"{u}rnberg},
  booktitle =	 {Geometric Partial Differential Equations---Part I},
  editor =	 {A. Bonito and R. H. Nochetto},
  series =	 {Handbook of Numerical Analysis},
  volume =	 21,
  publisher =	 {Elsevier},
  year =	 2020,
  pages =	 {275-423}
}

@Article{2005Acta,
  title =	 {Computation of geometric partial differential equations and mean curvature flow},
  author =	 {K. Deckelnick and G. Dziuk and C. M. Elliott},
    journal =	 {Acta Numer.},
   volume =	14,
   year =	2005,
   pages =  {139-232},

}

@Article{24SISCDuanLi,
  title =	 {New Artificial Tangential Motions for Parametric Finite Element Approximation of Surface Evolution},
  author =	 {B. Duan and B. Li},
    journal =	 {SIAM J. Sci. Comput.},
   volume =	46,
   year =	2024,
   pages =  {A587-A608},

}

@Article{24SISCDuan,
  title =	 {Energy-stable and mesh-preserving parametric {FEM} for mean curvature flow of surfaces},
  author =	 {B. Duan},
    journal =	 {SIAM J. Sci. Comput.},
   volume =	46,
   year =	2024,
   pages =  {A3873-A3896},

}

@Article{25SINUMduan,
  title =	 {Mesh-preserving and energy-stable parametric {FEM} for geometric flows of surfaces},
  author =	 {B. Duan},
    journal =	 {SIAM J. Numer. Anal.},
   volume =	63,
   year =	2025,
   pages =  {619-640},

}

@Article{2010FengKang,
  title =	 {Symplectic geometric algorithms for {H}amiltonian systems},
  author =	 {K.  Feng and M. Qin},
   journal =	 {Springer, Berlin},
   year =	 2010,
}

@Article{2025SISCLagrange,
  title =	 {Structure-preserving parametric finite element method for surface diffusion based on {L}agrange multiplier approaches},
  author =	 {H. Garcke and W. Jiang and C. Su and G. Zhang},
    journal =	 {SIAM J. Sci. Comput.},
   volume =	47,
   year =	2025,
   pages =  {A1983-A2011},

}

@Article{2025JCPG,
  title =	 {Isoparametric finite element methods for mean curvature flow and surface diffusion},
  author =	 {H. Garcke and R. N\"{u}rnberg and S. Praetorius and G. Zhang},
    journal =	 {J. Comput. Phys.},
   volume =	539,
   year =	2025,
   eid =  {114248},

}

@Article{2025JCPGaoLi,
  title =	 {Geometric-structure preserving methods for surface evolution in curvature flows with minimal deformation formulations},
  author =	 {G. Gao and B. Li},
    journal =	 {J. Comput. Phys.},
   volume =	524,
   year =	2025,
   eid =	 {113718},

}

@Article{2025JCPGaoY,
  title =	 {Structure-preserving parametric finite element methods for anisotropic surface diffusion flow with minimal deformation formulation},
  author =	 {Y. Guo and M. Li},
    journal =	 {Comput. Phys. Commun.},
   volume =	313,
   year =	2025,
   eid =	 {109620},

}

@Article{2020JCPGYZ,
  title =	 {Arbitrarily high-order linear energy stable schemes for gradient flow models},
  author =	 {Y. Gong and J. Zhao and Q. Wang},
    journal =	 {J. Comput. Phys.},
   volume =	419,
   year =	2020,
   eid =	 {109610},

}

@Article{Hairer,
  title =	 {Geometric {N}umerical {I}ntegration: {S}tructure-{P}reserving {A}lgorithms for {O}rdinary {D}ifferential {E}quations},
  author =	 {E. Hairer and C. Lubich and G. Wanner},
   journal =	 {Springer-Verlag, Berlin},
     year =	 2006,
}

@Article{1996Hairer,
  title =	 {Solving {O}rdinary {D}ifferential {E}quations {II}. {S}tiff and {D}ifferential {A}lgebraic {P}roblems},
  author =	 {E. Hairer and G. Wanner},
   journal =	 {Springer},
     year =	 1996,
}

@Article{2022NMLi,
  title =	 {Evolving finite element methods with an artificial tangential velocity for mean curvature flow and {W}illmore flow},
  author =	 {J. Hu and B. Li},
    journal =	 {Numer. Math.},
   volume =	152,
   year =	2022,
   pages =	 {127-181},

}

@Article{2024JCPCN,
  title =	 {A second-order in time, {BGN}-based parametric finite element method for geometric flows of curves},
  author =	 {W. Jiang and C. Su and G. Zhang},
    journal =	 {J. Comput. Phys.},
   volume =	514,
   year =	2024,
   eid =	 {113220},

}

@Article{20SIAMJMAJW,
  title =	 {Sharp-interface model for simulating solid-state dewetting in three dimensions},
  author =	 {W. Jiang and Q. Zhao and W. Bao},
    journal =	 {SIAM J. Appl. Math.},
   volume =	80,
   year =	2020,
   pages =	 {1654-1677},

}

@Article{2024SISCBDFk,
  title =	 {Stable {BDF} time discretization of {BGN}-based parametric finite element methods for geometric flows},
  author =	 {W. Jiang and C. Su and G. Zhang},
    journal =	 {SIAM J. Sci. Comput.},
   volume =	46,
   year =	2024,
   pages =	 {A2874-A2898},

}

@Article{2025JCPPC,
  title =	 {Predictor-corrector, {BGN}-based parametric finite element methods for surface diffusion},
  author =	 {W. Jiang and C. Su and G. Zhang and L. Zhang},
    journal =	 {J. Comput. Phys.},
   volume =	530,
   year =	2025,
   eid =	 {113901},

}

@Article{2026JiangarXiv,
  title =	 {Implicit-explicit {R}unge-{K}utta schemes for geometric flows},
  author =	 {W. Jiang and C. Su and K. Tang},
  year =	2026,
   note =	 {arXiv:2610.08019}

}

@Article{1992PRL,
  title =	 {Molecular-beam epitaxial growth and surface diffusion},
  author =	 {D. A. Kessler and H. Levine and L. M. Sander},
    journal =	 {Phys. Rev. Lett.},
   volume =	69,
   year =	1992,
   pages =	 {100-103},

}

@Article{2019NMLubich,
  title =	 {A convergent evolving finite element algorithm for mean
curvature flow of closed surfaces},
  author =	 {B. Kov\'{a}cs and B. Li and C. Lubich},
    journal =	 {Numer. Math.},
   volume =	143,
   year =	2019,
   pages =	 {797-853},

}

@Article{2021NMLubich,
  title =	 {A convergent evolving finite element algorithm for {W}illmore flow of closed surfaces},
  author =	 {B. Kov\'{a}cs and B. Li and C. Lubich},
    journal =	 {Numer. Math.},
   volume =	149,
   year =	2021,
   pages =	 {595-643},

}

@Article{2023LiXJCP,
  title =	 {High-order {L}agrange multiplier method for the coupled {K}lein-{G}ordon-{S}chr\"odinger system},
  author =	 {X. Li and Z. Sheng and L. Zhang},
    journal =	 {J. Comput. Phys.},
   volume =	493,
   year =	2023,
   eid =	 {112456},

}

@Article{26LiarXiv,
  title =	 {Convergence of the original {BGN} method for mean curvature flow},
  author =	 {Y. Li},
     year =	2026,
   note= {arXiv:2609.25402}

}

@Article{2025CiCPLiM,
  title =	 {Efficient energy-stable parametric finite element methods for surface diffusion flow and applications in solid-state dewetting},
  author =	 {M. Li and Y. Guo and J. Bi},
    journal =	 {Commun. Comput. Phys.},
   volume =	38,
   year =	2025,
   pages =	 {729-765},

}

@Article{1957JAPMullins,
  title =	 {Theory of thermal grooving},
  author =	 {W. W. Mullins},
    journal =	 {J. Appl. Phys.},
   volume =	28,
   year =	1957,
   pages =	 {333-339},

}

@Article{2026Pan,
  title =	 {Second-order area/volume-preserving {PFEMs} for surface diffusion via {S}impson-{B}oole geometric identities},
  author =	 {Z. Pan and J. Jia and L. Zhang},
   year =	2026,
   note =	 {arXiv:2606.29195}

}

@Article{2001MS,
  title =	 {Evolution of plane curves driven by a nonlinear function of curvature and anisotropy},
  author =	 {D. \v{S}ev\v{c}ovi\v{c} and K. Mikula},
    journal =	 {SIAM J. Appl. Math.},
   volume =	61,
   year =	2001,
   pages =	 {1473-1501},

}

@Article{15PRBWangY,
  title =	 {Sharp interface model for solid-state dewetting problems with weakly anisotropic surface energies},
  author =	 {Y. Wang and W. Jiang and W. Bao and D. J. Srolovitz},
    journal =	 {Phys. Rev. B},
   volume =	91,
   year =	2015,
   eid =	 {045303},

}

@Article{20SISCZQ,
  title =	 {A parametric finite element method for solid-state dewetting problems in three dimensions},
  author =	 {Q. Zhao and W. Jiang and W. Bao},
    journal =	 {SIAM J. Sci. Comput.},
   volume =	42,
   year =	2020,
   pages =	 {B327-B352},

}

@Article{2021IMAZhao,
  title =	 {An energy-stable parametric finite element method for simulating solid-state dewetting},
  author =	 {Q. Zhao and W. Jiang and W. Bao},
    journal =	 {IMA J. Numer. Anal.},
   volume =	41,
   year =	2021,
   pages =	 {2026-2055},

}

@Article{2026ZGH,
  title =	 {Arbitrary-order structure-preserving discretizations for geometric curvature flows},
  author =	 {G. Zhang and B. D.  Andrews and P. E. Farrell},
   year =	2026,
  note = {arXiv:2605.20371}

}

@Article{2023AdvZhang,
  title =	 {Arbitrary high-order structure-preserving methods for the quantum {Z}akharov system},
  author =	 {G. Zhang and C. Jiang},
    journal =	 {Adv. Comput. Math.},
   volume =	49,
   year =	2023,
   eid =	 {75},

}
\end{document}